\documentclass[11pt]{article}

\usepackage[letterpaper,margin=1in]{geometry}

\usepackage[T1]{fontenc}
\usepackage{amsmath}
\usepackage{amssymb}
\usepackage{amsthm}
\usepackage{mathtools}
\IfFileExists{newtxtext.sty}{%
  \usepackage{newtxtext}
  \usepackage[varvw]{newtxmath}
}{%
  \usepackage{mathptmx}
}

\usepackage{graphicx}
\usepackage[bottom]{footmisc}
\usepackage{comment}
\usepackage[english]{babel}

\providecommand{\index}[1]{}

\makeatletter
\renewenvironment{proof}[1][]{%
  \par\pushQED{\qed}%
  \normalfont\topsep6\p@\@plus6\p@\relax
  \trivlist
  \item[\hskip\labelsep\bfseries\itshape Proof%
    \if\relax\detokenize{#1}\relax\else\ (#1)\fi.]%
  \ignorespaces
}{%
  \popQED\endtrivlist\@endpefalse
}
\makeatother

\theoremstyle{plain}
\newtheorem{theorem}{Theorem}
\newtheorem{fact}[theorem]{Fact}
\newtheorem{conj}[theorem]{Conjecture}
\newtheorem{lem}[theorem]{Lemma}
\newtheorem{cor}[theorem]{Corollary}
\newtheorem{prop}[theorem]{Proposition}

\theoremstyle{definition}
\newtheorem{df}[theorem]{Definition}
\newtheorem{expl}[theorem]{Example}
\newtheorem{exc}[theorem]{Exercise}

\newtheorem{rmk}[theorem]{Remark}
\newtheorem{question}[theorem]{Question}

\usepackage[hidelinks,pdfusetitle]{hyperref}

\newcommand{\Rdos}{\mathbb{R}^2}
\newcommand{\Ran}{\mathbb{R}_{\text{an}}}
\newcommand{\Ranexp}{\mathbb{R}_{\text{an,exp}}}
\newcommand{\Hanexp}{\mathcal{H}_{\text{an,exp}}}

\newcommand{\TTanexp}{\mathbb{T}_{\text{an,exp}}}
\newcommand{\Lanexp}{\text{L}_{\text{an,exp}}}

\newcommand{\xii}{$\xi$ }
\newcommand{\level}{ \text{\normalfont level}}
\newcommand{\eh}{\text{\normalfont eh}}
\providecommand{\al}{}\renewcommand{\al}{\text{\normalfont al}}
\newcommand{\ir}{\text{\normalfont ir}}
\newcommand{\fr}{\text{\normalfont fr}}

\newcommand{\supp}{\text{supp}}

\providecommand{\rest}{}\renewcommand{\rest}[1]{\!\!\upharpoonright_{#1}}

\newcommand{\into}{\longrightarrow}

\renewcommand{\bar}{\overline}

\def\Ind#1#2{#1\setbox0=\hbox{$#1x$}\kern\wd0\hbox to 0pt{\hss$#1\mid$\hss}
	\lower.9\ht0\hbox to 0pt{\hss$#1\smile$\hss}\kern\wd0}

\def\Notind#1#2{#1\setbox0=\hbox{$#1x$}\kern\wd0\hbox to 0pt{\mathchardef
		\nn=12854\hss$#1\nn$\kern1.4\wd0\hss}\hbox to
	0pt{\hss$#1\mid$\hss}\lower.9\ht0 \hbox to
	0pt{\hss$#1\smile$\hss}\kern\wd0}

\providecommand{\set}{}\renewcommand{\set}[1]{\left\{#1\right\}}

\newcommand{\LL}{\mathbb{L}}
\newcommand{\NN}{\mathbb{N}}
\newcommand{\ZZ}{\mathbb{Z}}

\newcommand{\RR}{\mathbb{R}}
\renewcommand{\SS}{\mathbb{S}}
\providecommand{\CC}{}\renewcommand{\CC}{\mathbb{C}}
\newcommand{\TT}{\mathbb{T}}

\newcommand{\curly}[1]{\mathcal{#1}}
\newcommand{\A}{\curly{A}}
\newcommand{\B}{\curly{B}}
\newcommand{\C}{\curly{C}}
\providecommand{\D}{}\renewcommand{\D}{\curly{D}}
\providecommand{\E}{}\renewcommand{\E}{\curly{E}}
\newcommand{\F}{\curly{F}}

\renewcommand{\H}{\curly{H}}
\providecommand{\I}{}\renewcommand{\I}{\curly{I}}

\newcommand{\K}{\curly{K}}

\newcommand{\M}{\curly{M}}
\providecommand{\N}{}\renewcommand{\N}{\curly{N}}

\renewcommand{\P}{\curly{P}}

\renewcommand{\S}{\curly{S}}

\newcommand{\U}{\curly{U}}

\newcommand{\X}{\curly{X}}

\newcommand{\f}{\mathfrak{f}}

\newcommand{\h}{\mathfrak h}

\newcommand{\m}{\mathfrak{m}}

\newcommand{\p}{\mathfrak{p}}

\newcommand{\nn}{\mathbf{n}}

\newcommand{\bo}{\curly{B}}
\providecommand{\la}{}\renewcommand{\la}{\curly{L}}

\newcommand{\Ps}[2]{\mathbb{#1}\left[\!\left[#2\right]\!\right]}
\newcommand{\Pc}[2]{\mathbb{#1}\left\{#2\right\}}

\newcommand{\Gs}[2]{#1\left(\!\left(#2\right)\!\right)}

\begin{document}

\title{Hilbert's 16th problem and o-minimality}
\author{Patrick Speissegger}
\date{}

\maketitle

\begin{abstract}
I discuss a few topics at the intersection of o-minimality, Hardy fields and transseries that are inspired by Hilbert's 16th and Dulac's problems.  These notes arose out of a course taught at the Fields Institute in 2022 as part of the thematic program on Tame Geometry, Transseries and applications to Analysis and Geometry.
\end{abstract}

\section*{Introduction}

In my preprint \cite{Speissegger:2018aa}, I explain how o-minimality could contribute to solving Dulac's and Hilbert's 16th problems; below, I assume the reader is familiar with the terminology and ideas introduced in \cite{Speissegger:2018aa}.  

In these notes, I start by recalling a paper with Dolich \cite{Dolich:2008uj} that shows how the \hbox{o-minimality} discussed in \cite{Speissegger:2018aa} is, to a certain extent, a necessary condition for Dulac's Problem to hold.  I then go on to summarize three recent papers \cite{MR3744892,MR3934482,MR4078486} (a collaboration with Galal and Kaiser) that attempt to carry out first steps in the direction proposed in \cite{Speissegger:2018aa}.  

These first steps do not lead to o-minimality of the expansion of the real field by all transition maps\index{transition map} near elementary singularities\index{elementary singularity} of real analytic planar vector fields, as described in \cite{Speissegger:2018aa}.  Indeed, only transition maps\index{transition map} near hyperbolic\index{hyperbolic singularity} singularities (see Section \ref{ar_sec}) are considered, and I only show in \cite{MR3744892} that they belong to a Hardy field of germs at $0^+$---a necessary, but not sufficient, condition for o-minimality.  (I refer the reader to Miller \cite{MR2976990} for a discussion of Hardy fields in the o-minimal context.)

The next step towards obtaining o-minimality would be to construct multivariable analogues of this Hardy field, with closure properties such as those described in \cite{MR3349791}, but working with transseries instead of power series.  Such a method for proving \hbox{o-minimality} does not yet exist, but preliminary investigations with Kaiser reveal that we would need to extend the Hardy field obtained in \cite{MR3744892} into one that also extends the Hardy field of all germs definable in the o-minimal structure $\Ranexp$ (see Van den Dries, Macintyre and Marker \cite{Dries:1994tw}).  This is done in the papers \cite{MR3934482,MR4078486}.

These notes are intended as a reading guide for the four papers \cite{Dolich:2008uj,MR3744892,MR3934482,MR4078486}, explaining the main ideas and giving enough arguments to help understand the broader picture. 
They are organized as follows: in Section \ref{sec:1}, I recall the statement of Dulac's Problem.  I then go on to explain, in Section \ref{progression_sec}, how o-minimality appears naturally in the context of Dulac's Problem, based on \cite{Dolich:2008uj}.  These first two sections hold for general planar vector fields definable in some o-minimal expansion of the real field.

The remaining sections  deal only with real analytic vector fields on the sphere $\SS^2$, and only with their transition maps\index{transition map} near a hyperbolic\index{hyperbolic singularity} singularity.  The latter fall under Ilyashenko's class of ``almost regular\index{almost regular}'' germs, which I introduce in Section \ref{ar_sec}.  In Section \ref{first_Ilyashenko_algebra}, I describe the construction of the first Hardy field containing these germs.  This construction serves as the blueprint for the construction of the larger Hardy field, but for the latter, we need to figure out first which convergent transmonomials this blueprint construction still goes through with.  This leads to the analysis of the Hardy field of $\Ranexp$ in Section \ref{ranexp-hardy}, followed by the study of holomorphic continuations of all germs definable in $\Ranexp$ in Sections \ref{special_continuations} and \ref{ang_level}.  The construction of the larger Hardy field is then obtained in Section \ref{K-construction}.

\subsubsection*{Acknowledgements} I was supported in part by the Natural Sciences and Engineering Research Council of Canada, Discovery Grant RGPIN-2018-06555, and the Fields Institute through the thematic program on Tame Geometry, Transseries and applications to Analysis and Geometry.  I am especially grateful to Maria Mart\'in Vega for taking careful notes of my course lectures given as part of this thematic program.  The final draft of this preprint was compiled with the help of OpenMath OS, the large language model under the aegis of the SAIR Foundation.

\subsubsection*{Notation} 

For a set $A$ contained in a topological space $X$, we denote by $\bar A$ the closure of $A$, by $\ir(A)$ the interior of $A$, by $\partial A:= \bar A \setminus \ir(A)$ the \emph{boundary} of $A$, and by $\fr(A):= \bar A \setminus A$ the \emph{frontier} of $A$.

The \emph{right half-plane} is the set $$\CC^+ := \set{z \in \CC:\ \text{Re}(z) > 0};$$  more generally, for $a \in \RR$ we set $$H(a):= \set{z \in \CC:\ \text{Re}(z) > a}.$$

For $x = (x_1, \dots, x_n)$ and $\alpha = (\alpha_1, \dots, \alpha_n) \in \RR^n$, we set $$x^\alpha := x_1^{\alpha_1} \cdots x_n^{\alpha_n}.$$  $\Ps{R}{x}$ denotes the set of all \emph{power series} $F(x) = \sum_{\alpha \in \NN^n} a_\alpha x^\alpha$, where $a_\alpha \in \RR$ for each $\alpha$.  Also, $\Pc{R}{x}$ denotes the subring of all \emph{convergent} power series $F(x) = \sum a_\alpha x^\alpha \in \Ps{R}{x}$, which means that there exists a \emph{polyradius} $r = (r_1, \dots, r_n) \in (0,\infty)^n$ such that $$\|F\|_r := \sum |a_\alpha| r^\alpha < \infty.$$

\section{Dulac's Problem}
\label{sec:1}

Let $U \subseteq \RR^2$ be open, $\xi: U \longrightarrow \mathbb{R}^2 $ be a $C^1$ vector field and $$\text{Sing}(\xi):=\{ z\in U : \space \xi(z)=0  \}$$ the set of singular points of $\xi$. By the general theory of ordinary differential equations, for every $z\notin \text{Sing}(\xi) $, there exists a unique maximal connected one-dimensional $C^1$ manifold $L \subseteq U \setminus \text{Sing}(\xi)$ such that $z\in L$ and $\xi(z')\in T_{z'}L$ for every $z'\in L$.  (In general, $L$ is only immersed, not embedded.)  We call such an $L$ a \emph{leaf} of $\xi$, and the family of all leaves of $\xi$ defines a \emph{foliation} $\mathcal{F}_\xi$ of $U \setminus \text{Sing}(\xi)$, see Camacho and Lins Neto \cite{Camacho:1985ws}.

\begin{df} \label{cycle_df}
	A \emph{cycle}\index{cycle} of $\xi$\index{cycle|textbf} is a compact leaf of $\xi$.
\end{df}
 
 \begin{lem} \label{jordan}
 Every cycle\index{cycle}\index{cycle} of $\xi$ is a simple closed curve in $\mathbb{R}^2$. 
 	\begin{proof}  Let $L$ be a cycle\index{cycle}\index{cycle} of $\xi$.  The Flowbox Theorem (Theorem 7 of Chapter 5 in Spivak \cite{Spivak:1979bh}) and the compactness of $L$ imply that $L$ is an embedded submanifold of $\RR^2$.
 	Again by compactness, there are $k \in \NN$ and charts $\varphi_i:(a_i,b_i) \into L$ that cover $L$, with $a_i,b_i \in \RR$, for $i=1, \dots, k$.  The facts that $L$ is closed and these charts cover $L$ imply that, for each $i$, there are $j_i, h_i \ne i$ such that the transition map\index{transition map} $\varphi_{j_i}^{-1} \circ \varphi_i$ is defined on an interval $(a_i,c_{j_i})$, and the transition map\index{transition map} $\varphi_{h_i}^{-1} \circ \varphi_i$ is defined on an interval $(c_{h_i},b_i)$, for some $c_{j_i}, c_{h_i} \in (a_i,b_i)$.  We leave it to the reader to conclude that $L$ is homeomorphic to $S^1$.
 \end{proof}
 \end{lem}

Let $C$ be a cycle\index{cycle}\index{cycle} of $\xi$.  Definition \ref{cycle_df} and the Jordan Separation Theorem imply that  the complement $\RR^2 \setminus C$ has exactly two connected components.  In this situation, we denote by  $C_1$ and $C_2$  the bounded and unbounded connected components of $\RR^2 \setminus C$, respectively.

Writing
$
	\xi(z)=\left(  \xi_1(z), \xi_2(z)  \right),
$
we define a normal vector field $\xi^\perp:U \into \RR^2$ by
\begin{equation*}
	\xi^\perp (z):= \left(  -\xi_2(z), \xi_1(z)  \right).
\end{equation*}
Given $i \in \{1,2\}$ and $p \in C$, we say that $\xi^\perp$ \emph{points into $C_i$ at $p$} if any  curve $\gamma:(-\epsilon,\epsilon) \into \RR^2$, where $\epsilon > 0$, $\gamma'(t)=\xi^\perp(\gamma(t))$ for all $t$ and $\gamma(0)=p$, satisfies $\gamma(t) \in C_i$ for all sufficiently small $t>0$. 

 \begin{exc} \label{point_exc}
	Show that, along the cycle\index{cycle}\index{cycle} $C$, the vector field $\xi^\bot$ always points into the same connected component $C_i$.  (Hint: use the Flowbox Theorem.)
%

 \end{exc}

\begin{df}
	A cycle\index{cycle}\index{cycle} $C$ of $\xi$ is a \emph{limit cycle}\index{limit cycle|textbf}\index{limit cycle} of $\xi$, if there exists a neighborhood of $C$ that contains no other cycle\index{cycle}\index{cycle} of $\xi$.
\end{df}
 
\begin{exc} \label{cinfty_counter_expl}
	Find a $C^\infty$ vector field $\xi$ that has infinitely many limit cycles\index{limit cycle}\index{limit cycle}.
\end{exc}

If $U = \RR^2$, one possible reason for having infinitely many limit cycles\index{limit cycle}\index{limit cycle} is the nature of the germ of $\xi$ at $\infty$: considering $\xi$ as a vector field on $\SS^2 \setminus \{\infty\}$, where $\infty$ denotes the ``North Pole'' of $\SS^2$, the nature of the germ of $\xi$ at $\infty$ is unspecified above.

\begin{conj} \label{conjectures}
	\begin{enumerate}
		\item \textbf{Dulac's Problem:} A real analytic vector field \xii on the sphere $\SS^2$ has finitely many limit cycles\index{limit cycle}\index{limit cycle}.
		\item A vector field $\xi$ on $\RR^2$ that is definable in an o-minimal structure has finitely many limit cycles\index{limit cycle}\index{limit cycle}.
	\end{enumerate}
\end{conj}

Note that, since $\SS^2$ is definable in any o-minimal expansion of the real field and differs from $\RR^2$ by a single point, a definable vector field $\xi$ on $\RR^2$ always extends to a definable vector field on $\SS^2$.

Dulac's problem is related to Hilbert's 16th problem, which states that if $\xi$ is a polynomial vector field, then there is a uniform bound on the number of limit cycles\index{limit cycle}\index{limit cycle} in terms of $\text{deg}(\xi)$.  Both problems have a long and varied history; see Ilyashenko \cite{Ilyashenko:2002fk} for an extensive account up to the turn of the millennium.  Since then, Ilyashenko announced in his Coxeter Lectures at our Fields Program in 2022 (after the end of this course!) that his proof of Dulac's Problem contained a gap.  At the time of finalizing these notes (Spring of 2025), both Dulac's Problem and Hilbert's 16th Problem remain open.

\section{A global progression map for definable planar vector fields} \label{progression_sec}

In this section, we outline a model-theoretic characterization of Conjecture \ref{conjectures}(2) found in Dolich and Speissegger \cite{Dolich:2008uj} (Theorem \ref{D-S} below).
To begin, we again fix a vector field $\xi = (\xi_1,\xi_2):U \into \RR^2$, with $U \subseteq \RR^2$ open. 

\begin{df}
	Let $M\subseteq U$ be a $C^1$ manifold.
	\begin{enumerate}
		\item $M$ is \emph{transverse to \xii at $z\in M$}\index{transverse|textbf} if $\xi(z)\notin T_z M $. $M$ is \emph{transverse to \xii}\index{transverse} if it is transverse at every $z\in M$.
		\item $M$ is \emph{tangent to \xii at $z\in M$}\index{tangent|textbf} if $\xi(z)\in T_z M $. $M$ is \emph{tangent to \xii}\index{tangent} if it is tangent at every $z\in M$.
		\item The flow of $\xi$ defines a linear order $<_L$ on each leaf $L$ of $\xi$ as follows: given $z,z' \in L$, we set $z <_L z'$ if and only if there are $-\infty < a < b < \infty$ and a $C^1$ curve $\gamma:[a,b] \into L$ such that $\gamma(a) = z$, $\gamma(b) = z'$ and $\gamma'(t) = \xi(\gamma(t))$ for all $t \in [a,b]$.
	\end{enumerate}
\end{df}

\begin{lem}[Khovanskii \cite{Khovanskiui:1991sy}] \label{lemma:R-L}
	Let $C$	be a cycle\index{cycle}\index{cycle} of \xii and $M\subseteq U$ be a connected $C^1$ manifold that is transverse to\index{transverse} \xii and of dimension 1. Then $M\cap C$ contains at most one point.
\end{lem}

\begin{proof}
	Assume $M\cap C\subseteq \Rdos$ contains at least two distinct points $z_0 \ne z_1$. As $M$ is connected, there is a $C^1$ map $\varphi : [0,1]\longrightarrow M$ such that $\varphi(i)=z_i$ for $i=0,1$. 
	Since $M$ is transverse to\index{transverse} $\xi$ and $C$ is compact, the set $M\cap C$ is finite; so we may assume that $\varphi(t)\notin C$ for $t\in (0,1)$. Since $\varphi\left((0,1)\right)$ is connected, we may assume that it is contained in $C_j$ for some $j\in \{ 1,2\}$.
	
	Now define $g: [0,1]\rightarrow \mathbb{R}$ by $g(t):=\varphi'(t)\cdot \xi^\bot(\varphi(t))$. Then $g$ is continuous, and since $\xi^\bot$ always points into the same $C_j$ and $M$ is transverse to\index{transverse} $\xi$, we must have that $g(0)$ and $g(1)$ have opposite sign. So by the Intermediate Value Theorem, there exists $t_0\in (0,1)$ such that $g(t_0)=0$, which means that $M$ is tangent to\index{tangent} $\xi$ at $\varphi(t_0)$, a contradiction. 
\end{proof}

\begin{df} \label{rolle_leaf}
	A leaf $L$ of $\xi$ is a \emph{Rolle leaf}\index{Rolle leaf|textbf} of $\xi$ if, for every $C^1$ curve $\delta: [0,1]\longrightarrow U$ with $\delta(0), \delta(1)\in L$, there exists $t\in [0,1]$ such that $\delta'(t)$ is tangent to\index{tangent} $\xi(\delta(t))$. 
\end{df}

Thus Lemma \ref{lemma:R-L} states that every cycle\index{cycle}\index{cycle} of $\xi$ is a Rolle leaf\index{Rolle leaf} of $\xi$.
Let $\mathbb{R}_\xi$ be the expansion of the real field by $\xi$, and let $\mathcal{P}(\mathbb{R}_\xi)$ be its pfaffian closure as defined in \cite{Speissegger:1999nt}.

\begin{fact}[\cite{Speissegger:1999nt}] \label{pfaff_fact}
	If $\,\mathbb{R}_\xi$ is o-minimal, then so is $\mathcal{P}(\mathbb{R}_\xi)$.
\end{fact}

By definition, for every open $V \subseteq U$ definable in $\RR_\xi$, every Rolle leaf\index{Rolle leaf} of $\xi\rest{V}$ is definable in $\mathcal{P}(\mathbb{R}_\xi)$.  Hence:

\begin{cor}\label{cor:xiominimal}
	If $\,\mathbb{R}_\xi$ is o-minimal, then the expansion of $\,\RR_\xi$ by all cycle\index{cycle}\index{cycle}s of $\xi$ is also o-minimal.
\end{cor}

From now on, we assume that $U = \RR^2$ and $\mathbb{R}_\xi$ is o-minimal.

\begin{exc}
	The following sets are definable in $\mathbb{R}_\xi$:
	\begin{enumerate}
		\item the set of singularities $$\text{Sing}(\xi) = \set{x \in M:\ \xi(x) = 0};$$
		\item for any definable $C^1$-manifold $M\subseteq \Rdos$, the set $$\text{Trans}_ \xi(M):= \{ z\in M: M  \text{ is transverse to }\xi \text{ at }z  \};$$
		\item for any definable $C^1$-manifold $M\subseteq \Rdos$, the set $$\text{Tan}_ \xi(M):= \{ z\in M: M \text{ is tangent to }\xi \text{ at }z  \}.$$

	\end{enumerate}
\end{exc}

Thus, by o-minimality, there is a $C^1$ cell decomposition $\mathcal{C}$ compatible with $\text{Sing}(\xi)$ and such that each $C\in \mathcal{C}$ is either tangent or transverse to\index{transverse} $\xi$.
Refining $\mathcal{C}$, we may assume that $\C$ is a \emph{stratification}\index{stratification|textbf}; that is, whenever $C,D \in \C$ are such that $C \cap \bar{D} \ne \emptyset$, we have $C \subseteq \bar{D}$.

\begin{lem}\label{lemma:refinement}
	We can refine $\mathcal{C}$ such that for every open cell $C\in \mathcal{C}$ exactly one of the following holds:
	\begin{enumerate}
		\item Every leaf of the restriction $\xi\rest{C}$ of $\xi$ to $C$ is a vertical segment.
		\item Every leaf of $\xi\rest{C}$ is the graph of a $C^1$ function $g_L: I_L\longrightarrow \mathbb{R}$ where $I_L \subseteq \RR$ is an open interval.
	\end{enumerate}
\end{lem}
\begin{proof}
	First, refine $\C$ such that the signs of $\xi_1$ and $\xi_2$ are constant on every $C\in \mathcal{C}$. 
	
	Second, fix an open $C$. If $\xi_1\vline_C=0$, then every leaf of \xii is a fiber $\{a\} \times C_a$ for some $a\in \mathbb{R}$, so Case 1 holds.
	
	So assume that $\xi_1\vline_C$ has constant non-zero sign. Note that every vertical line is a Rolle leaf\index{Rolle leaf} of the constant vector field $(0,1)$ on $\RR^2$.
	The assumption that $\xi_1\vline_C$ has constant non-zero sign means that any leaf $L$ of \xii in $C$ is transverse to\index{transverse} the constant vector field $(0,1)$.  Arguing as in the proof of Lemma \ref{lemma:R-L}, we conclude that $L$ intersects every vertical line in at most one point, so that Case 2 holds.  
\end{proof}

We now fix a refinement $\mathcal{C}$ obtained from Lemma \ref{lemma:refinement}.

\begin{cor} \label{open_cell_cor}
	Let $C\in \mathcal{C}$ be open such that $C\cap \text{Sing}(\xi)=\emptyset$, and let $L$ be a leaf of $\xi\rest{C}$.  Then $L$ is a Rolle leaf\index{Rolle leaf}, and $\fr(L)$ has at most two points.
\end{cor}

\begin{proof}
	Lemma \ref{lemma:refinement} implies that $L$ separates $C \setminus L$ into two components.  Arguing as in the proof of Lemma \ref{lemma:R-L}, we conclude that $L$ is a Rolle leaf\index{Rolle leaf} of $\xi\rest{C}$ and hence definable in the o-minimal structure $\P(\RR_\xi)$.  Using again Lemma \ref{lemma:refinement}, it follows that its frontier has at most two points.
\end{proof}

\begin{exc} \label{local_definability}
	Let $z\in \mathbb{R}^2\setminus \text{Sing}(\xi)$. Show that there exists a neighbourhood $U$ of $z$ such that the leaf of $\xi\rest{U}$ that contains $z$ is a Rolle leaf\index{Rolle leaf}.
\end{exc}

Let $\C_{\text{trans}}:= \{C \in \C:\ C$ is transverse to\index{transverse} $\xi\}$, and set $$B:= \bigcup \mathcal{C}_{\text{trans}} \cup \{\infty \}.$$  Note that $B$ contains no singular points of $\xi$; we are adding the point $\infty$ to represent all singular points of $\xi$ in the construction below.

We fix $z \in B$, and we define $f(z) \in B$ as the ``next'' point in $B$ following $z$ in the direction of the flow of $\xi$, as follows: if $z = \infty$, we set $f(z):= \infty$.  So we assume that $z \ne \infty$, and we fix a neighbourhood $U$ of $z$ such that the leaf $L_z$ of $\xi\rest{U}$ containing $z$ is a Rolle leaf\index{Rolle leaf}, hence definable in $\P(\RR_\xi)$.  By o-minimality and after shrinking $U$ if necessary, there are exactly two cells $C,D \in \C$ such that both $C \cap L_z$ and $D \cap L_z$ are connected and $$L_z = (C \cap L_z) \cup \{z\} \cup (D \cap L_z)$$ is a partition of $L_z$.  After switching $C$ and $D$, we may assume that $v <_{L_z} z <_{L_z} w$ for all $v \in C \cap L_z$ and all $w \in D \cap L_z$.  Thus, the next point in $B$ after $z$ in the direction of the flow of $\xi$ must lie in the closure of the cell $D$, and we distinguish two cases:\medskip

\noindent\textbf{Case 1:} $\dim(D) = 1$.  Then $D \cap L_z$ is an open subset of $D$, so by our choice of $\C$, the cell $D$ is tangent to\index{tangent} $\xi$, hence $D \cap B = \emptyset$.  Moreover, $z$ is one of the two frontier points of $D$; let us denote by $z'$ the other frontier point of $D$.  If $z' \in \text{Sing}(\xi)$, we set $f(z):= \infty$.  Otherwise, the singleton set $\{z'\}$ is a member of $\C$ that is transverse to\index{transverse} $\xi$, so belongs to $B$, and we set $f(z):= z'$.  \medskip

\noindent\textbf{Case 2:} $\dim(D) = 2$.  Then $D$ is an open cell and $D \cap L_z$ is a connected one-dimensional manifold that is tangent to\index{tangent} $\xi$.  Thus, there is a unique leaf $L$ of $\xi\rest{D}$ that contains $D \cap L_z$, and we have $L \cap B = \emptyset$.  By Lemma \ref{lemma:refinement}, $L$ has exactly two frontier points, both contained in the frontier of $D$.  One of these is $z$, and we denote by $z'$ the other one.  If $z' \in \text{Sing}(\xi)$, we set again $f(z):= \infty$.  So assume $z' \notin \text{Sing}(\xi)$, and we claim that $z' \in B$.  This follows as in Case 1 if $\{z'\} \in \C$, so we also assume that $\{z'\} \notin \C$.  Let $E \in \C$ be such that $z' \in E$; since $\C$ is a stratification\index{stratification} and $z' \in \bar{D}$, we have $E \subseteq \bar{D}$.  Thus $\dim(E) = 1$, and the Uniqueness Theorem for solutions of ODEs, together with our choice of $\C$, now implies that $E$ is transverse to\index{transverse} $\xi$.  This proves the claim, and we define $f(z):= z'$ in this case.

\begin{df}
	The map $f:B\longrightarrow B$ defined above is called a \emph{forward progression map}\index{forward progression map|textbf} of $\xi$.  
	
	We are now interested in finite compositions of $f$ with itself: we let $f^0:B \into B$ be the identity map, and for $N \in \NN$ we define $f^N:B \into B$ by induction on $N$ as $f^N:= f \circ f^{N-1}$.
\end{df}
 
\begin{prop}
	There exists $N\in \mathbb{N}$ such that $z\in B$ lies on a cycle\index{cycle}\index{cycle} of $f$ if and only if $f^N(z)=z$.
\end{prop}

\begin{proof}
	Let $C$ be a cycle\index{cycle}\index{cycle} of $\xi$.  Then for every $z \in C \cap B$, we have $f(z) \in C \cap B$ and $f(z) \ne z$.  So, by Lemma \ref{lemma:R-L}, there exists an $n\in \{ 1,\ldots , |\mathcal{C}_{\text{trans}}|   \}$ such that $f^n(z)=z$.  Now take $N:=\text{lcm}\{ 1,\ldots , |\mathcal{C}_{\text{trans}}|   \}$.
\end{proof}

Let $D\in \mathcal{C}_{\text{trans}}$.  Then the set 
\begin{equation*}
	\text{Fix}(D):=\{  z: f^N(z)=z  \}
\end{equation*}
consists exactly of those $z \in D$ that lie on a cycle\index{cycle}\index{cycle} of $\xi$.  If $D$ has dimension 1, there is a definable linear order $<_D$ on $D$ such that the topology induced on $D$ from $\RR^2$ is the $<_D$-order topology.  So we define
\begin{equation*}
\text{IFix}(D):=\{  z\in \text{Fix}(D): z \text{ is } <_D\text{-isolated in }  \text{Fix}(D) \}.
\end{equation*}
Therefore, Dulac's Problem holds for \xii if and only if $
\text{IFix}(D)$ is finite for every $D\in \mathcal{C}_{\text{trans}}$.
Defining the first-order structure
$$\mathcal{B}:=\Big( B;\{ D:\ D\in \mathcal{C}_{\text{trans}}\},\{  <_D:\ D\in \mathcal{C}_{\text{trans}},\ \dim(D) = 1\}, f \Big),$$
we obtain an even stronger characterization of Dulac's Problem:

\begin{theorem}[\cite{Dolich:2008uj}] \label{D-S}
	Dulac's Problem for \xii holds if and only if, for each $D\in \mathcal{C}_{\text{trans}}$, the structure induced on $D$ from $\mathcal{B}$ is o-minimal.
\end{theorem}

The proof of this theorem is lengthy, as it is based on a quantifier elimination for the structure $\bo$ in a slightly expanded language; we refer the reader to \cite{Dolich:2008uj} for the details.

To understand what this theorem means, consider the following observation obtained in its proof:

\begin{prop}[\cite{Dolich:2008uj}]
	For every $D,D'\in \mathcal{C}_{\text{trans}}$, there are maximal subintervals $I\subset D$ and $I'\subset D'$ such that the map $$f_{D,D'}:= f\rest{I}:I \into I'$$ is an order isomorphism.
\end{prop}

We call the maps $f_{D,D'}$ above the \emph{forward correspondence maps} associated to $\bo$.  Setting $$\bo':= \Big( B;\{ D:\ D\in \mathcal{C}_{\text{trans}}\},\{  <_D:\ D\in \mathcal{C}_{\text{trans}}\}, \{f_{D,D'}:\ D,D' \in \C_{\text{trans}}\} \Big),$$ it is straightforward to see (using the above fact) that the structures $\B$ and $\B'$ are interdefinable.  

\begin{figure} \label{transition_fig}
	\includegraphics[scale=.5]{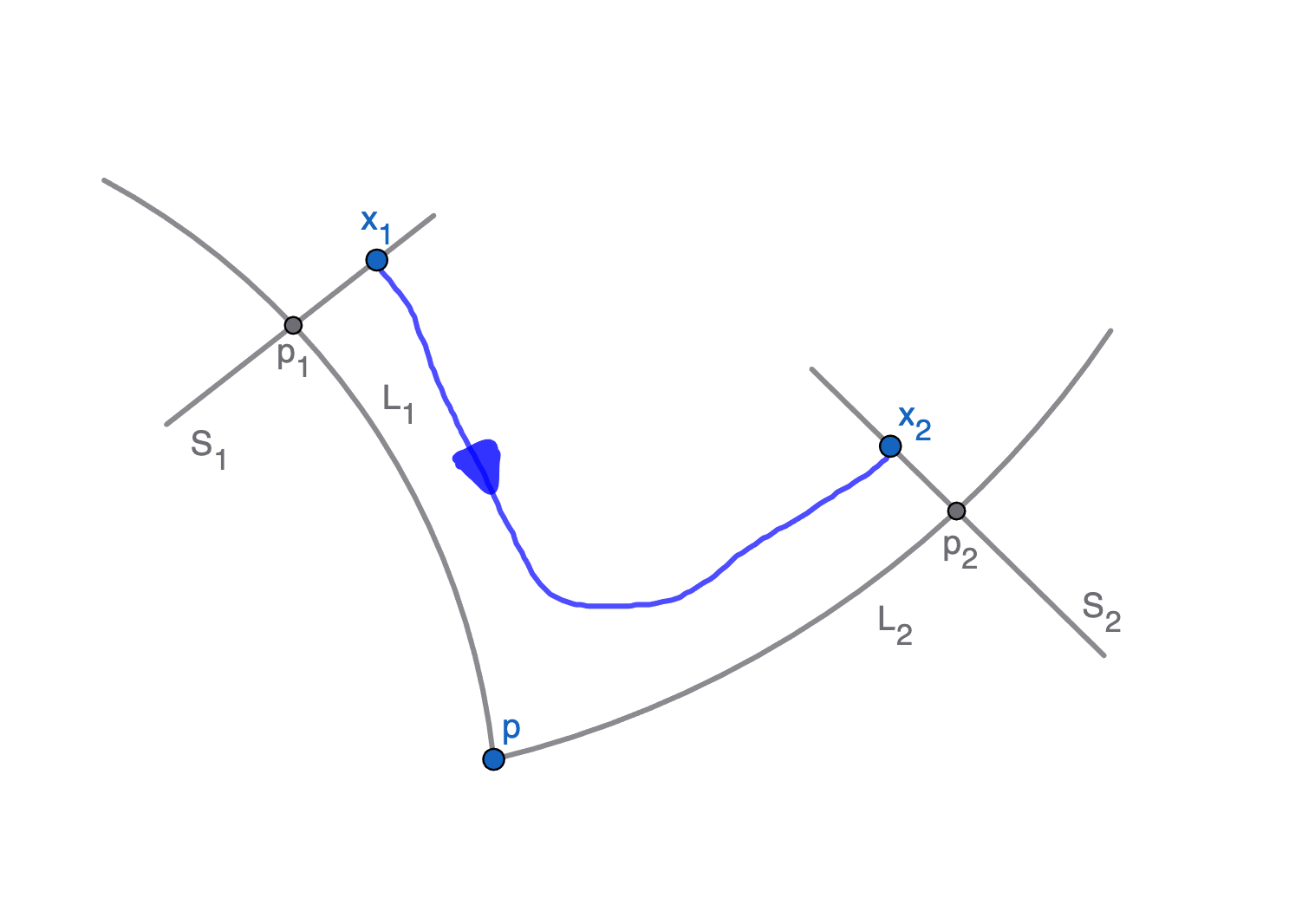}
	\caption{A transition map $x_2 = \varphi(x_1)$ near the singularity $p$}
\end{figure}

These correspondence maps are, in turn, related to the transition maps of $\xi$ near a singularity\index{transition map|textbf} $p$ of $\xi$.  These transition maps\index{transition map} arise whenever there are an open neighbourhood $U$ of $p$ and two leaves $L_1$ and $L_2$ of $\xi\rest{U\setminus\{p\}}$ such that the following hold:
\begin{enumerate}
	\item $p \in \bar{L_i}$ and $L_i$ has a limit tangent at $p$, for each $i$;
	\item the direction of $\xi$ along $L_1$ is towards $p$, and the direction of $\xi$ along $L_2$ is away from $p$;
	\item the set $L:= L_1 \cup \{p\} \cup L_2$ separates $U \setminus L$ into two connected components $U_1$ and $U_2$;
	\item every leaf of $\xi\rest{U}$ contained in $U_1$ does not contain $p$ in its closure (see Figure \ref{transition_fig}).
\end{enumerate} 
In this situation, we add two segments $S_i$ such that $S_i \cap L_i = \{p_i\}$ and $S_i$ is transverse to\index{transverse} $\xi$, for $i=1,2$, and we equip $S_i$ with a real coordinate $x_i$ that assigns $x_i=0$ to $p_i$ and that is positive on $S_i \cap U_1$.  Then there are intervals $(0,\epsilon_i) \subseteq S_i$ and a bijective map $\varphi:(0,\epsilon_1) \into (0,\epsilon_2)$ such that, for each $x_1 \in (0,\epsilon_1)$, the points $x_1$ and $x_2 = \varphi(x_1)$ belong to the same leaf of $\xi\rest{U}$; this map is called a \emph{transition map}\index{transition map} of $\xi$ near $p$.

Arguing as in Exercise \ref{local_definability} and shrinking $U$ if necessary, the leaves $L_i$ are definable in $\P(\RR_\xi)$.  Thus, working in $\P(\RR_\xi)$, we may refine $\C$ to be compatible with each $L_i$ and each $S_i$.  In this situation, the transition map\index{transition map} $\varphi$ is a composition of some of the correspondence maps $f_{D,D'}$; in particular, it is definable in the \hbox{o-minimal} structure $\bo$.  Therefore:

\begin{cor} \label{dulac_cor}
	If Dulac's Problem holds for $\xi$, then all transition maps\index{transition map} of $\xi$ are definable in some o-minimal structure. \qed
\end{cor}

Conversely, based on Dulac's original strategy, I show in \cite{Speissegger:2018aa} that Dulac's Problem follows from the o-minimality of the expansion of $\,\Ran$ by all transition maps\index{transition map} near elementary singularities\index{elementary singularity} of real analytic vector fields on $S^2$.  (See Section \ref{ar_sec} below for a brief discussion of the various types of singularities.)  In order to prove the o-minimality (which is an open problem), we still need to fully understand various properties of these transition maps\index{transition map}; most notably, that they are contained in some Hardy field of germs of functions (see the introduction).

\section{Almost regular germs} \label{ar_sec}

From now on, we assume that \xii has a real analytic extension to $\mathbb{S}^2$; in particular, \xii is definable in $\Ran$.  Our goal in this section is to describe one type of transition map\index{transition map} of $\xi$, for which we then construct a quasianalytic algebra containing them in Section \ref{first_Ilyashenko_algebra}.

	
\begin{exc}
	Show that all but finitely many singularities of $\xi: \mathbb{S}^2 \longrightarrow \Rdos$ are removable.
\end{exc}

By the previous exercise, we may assume that $\text{Sing}(\xi)$ is finite.  Following Dulac's arguments in \cite{Dulac:1923fk}, we also assume that each singularity is of the following kind: denote by  $J_\xi(z)$ the Jacobian matrix of  \xii at $z\in \mathbb{S}^2$.  Then $z$ is an \emph{elementary}\index{elementary singularity|textbf} singularity if at least one of the eigenvalues of $J_\xi(z)$ is nonzero.


\begin{df} \label{phase_portraits}
	There are four types of elementary singularities\index{elementary singularity} with corresponding associated phase portraits: let $z \in \SS^2$ be an elementary singularity\index{elementary singularity} with eigenvalues $\lambda, \mu \in \CC$ of $J_\xi(z)$.
	\begin{enumerate}
		\item \emph{Center/focus}: $\lambda$ and $\mu$ are nonreal complex conjugates.
		\item \emph{Saddle}: Both $\lambda$ and $\mu$ are real and satisfy $\lambda \mu<0$.
		\item \emph{Node}: Both $\lambda$ and $\mu$ are real and satisfy $\lambda \mu > 0$.
		\item \emph{Saddle-node}: Both $\lambda$ and $\mu$ are real, and one of them is 0.
	\end{enumerate}
\end{df}

	A singular point $z$ of \xii is \emph{hyperbolic} if the eigenvalues\index{hyperbolic singularity|textbf} of $J_\xi(z)$ both have nonzero real part; in the list above, these are the singularities of Types 2 and 3, together with a focus of Type 1.  Transition maps\index{transition map}, however, arise only near saddles and saddle-nodes: at a node every leaf approaches $z$, or every leaf leaves it, and the leaves of a focus spiral into $z$ without a limit tangent, so in neither case are there leaves $L_1$ and $L_2$ as required above.

\begin{rmk} \label{generic_rmk}
	Saddles are generic in the following sense: given a real analytic family $\{ \xi_\mu : \mu \in \RR^n  \}$ of vector fields on $\mathbb{S}^2$, assume that $\xi_{0}$ has only saddles.  Since $\det J_{\xi_\mu}(z)$ is a quadratic polynomial whose coefficients are real analytic functions on $\RR^n \times \SS^2$, continuity of roots implies that, for every $z \in \SS^2$, there are an open box $B_z \subseteq \RR^n$ containing 0 and a neighbourhood $U_z$ of $z$ such that every singularity of $\xi_\mu$ contained in $U_z$ is a saddle, for every $\mu \in B_z$.  Since $\{0\} \times \SS^2$ is compact, it follows that there is an open box $B \subseteq \RR^n$ containing $0$ such that $\xi_\mu$ has only saddles, for all $\mu\in B$.
\end{rmk}

We next describe the nature of transition maps\index{transition map} near saddle singularities, following Ilyashenko \cite{Ilyashenko:1991fk} and Ilyashenko and Yakovenko \cite[Section 24]{Ilyashenko:2008fk}.  Their holomorphic continuations have, in general, a branch point at $0$; thus, the natural chart to describe these continuations in is the \emph{logarithmic chart} at $+\infty$, where we replace $x$ near 0 by $e^{-z}$ near $+\infty$.  Moreover, their asymptotic expansions at $+\infty$ belong, in general, to the set of transseries $\TT$; see Appendix A of Aschenbrenner et al. \cite{MR3585498}  for the definition of, and further details on, transseries.

\begin{figure}[htb] 
	\label{sqd_figure}
	\begin{center}
		\includegraphics[scale = 0.3]{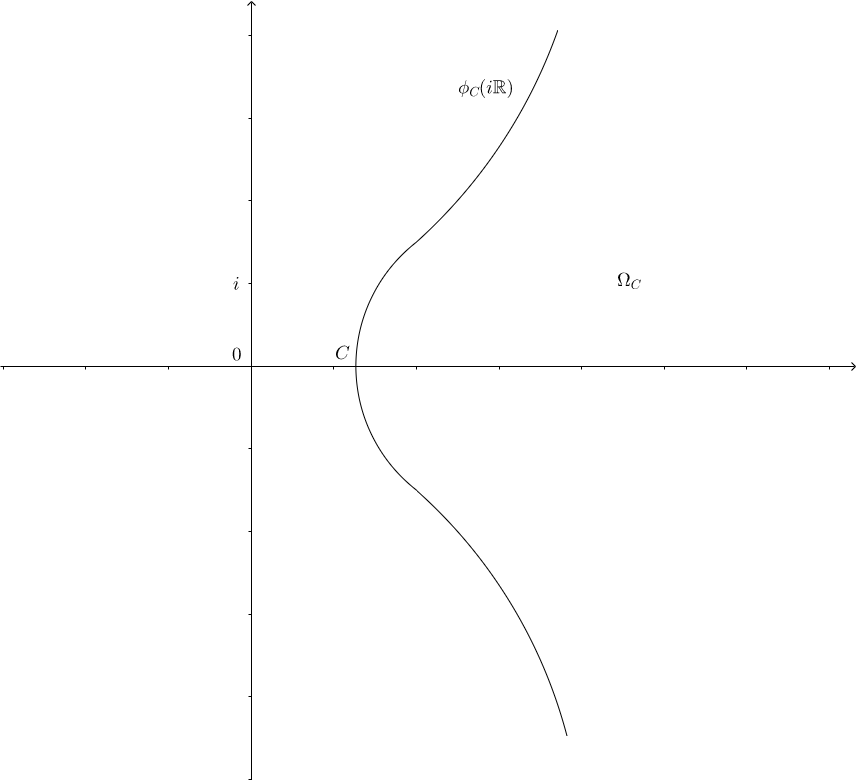} \caption{A standard quadratic domain and its boundary $\phi_C(i\RR)$} 
	\end{center}
\end{figure}

\begin{df}
	\begin{enumerate}
	\item A subset $\Omega \subset \mathbb{C}$ is a \emph{standard quadratic domain}\index{standard quadratic domain|textbf} (see Figure \ref{sqd_figure}) if
	\begin{equation*}
		\Omega= \Omega_C := \varphi_C(\mathbb{C}^+),
	\end{equation*}
	where $C>0$ and $\varphi_C : H(-1)  \longrightarrow  H(-1)$ is the map defined by
	\begin{equation*}
		\varphi_C(z):= z+ C\sqrt{1+z}.
	\end{equation*}
	\item A \emph{Dulac series}\index{Dulac series|textbf} (in the logarithmic chart) is a transseries of the form
	\begin{equation*}\label{eq:Dulacserie}
		c_0 e^{-\alpha_0 z} + \displaystyle\sum_{n= 1}^{\infty} p_n(z) e^{-\alpha_n z},
	\end{equation*}
	where $c_0>0$, $p_n(z) \in \mathbb{R}[z]$ for $n= 1, 2, \ldots$ and
		$$0<\alpha_0< \alpha_1< \cdots \text{ with } \lim_{n\rightarrow \infty} \alpha_ n = \infty.$$
	\end{enumerate}
\end{df}

\begin{exc} \label{dulac_series_comp}
	\begin{enumerate}
		\item Show that the map $\varphi_C$ is biholomorphic.
		\item Let $C,\nu>0$.  Show that $\nu \cdot \Omega_C \subseteq \Omega_C$ if $\nu \ge 1$, while $\nu \cdot \Omega_C \subseteq \Omega_{\nu C}$ if $\nu \le 1$.
		\item Show that the set of Dulac series\index{Dulac series} is closed under \emph{log-composition}; that is, for Dulac series\index{Dulac series} $F$ and $G$, the composition $F \circ (-\log) \circ G$ is again a Dulac series\index{Dulac series}.  (Making sense of this composition is part of this exercise; note that the assumption $c_0 > 0$ is crucial here.)
	\end{enumerate}

\end{exc}
 \begin{df}
 	Let $f:(0,\varepsilon)\longrightarrow (0,\delta)$ be a real analytic function such that $\displaystyle \lim\limits_{t\rightarrow 0^+}f(t)=0. $ We call $f$ \emph{almost regular}\index{almost regular|textbf} if there exist
 	\begin{itemize}
 		\item a Dulac series\index{Dulac series} $T(f)=	c_0 e^{-\alpha_0 z} + \displaystyle\sum_{n= 1}^{\infty} p_n(z)e^{-\alpha_n z}$, and
 		\item a standard quadratic domain\index{standard quadratic domain} $\Omega$ and a bounded, holomorphic map $\bar{f}:\Omega \longrightarrow \mathbb{C}$, called a \emph{holomorphic continuation of $f$ in the logarithmic chart},
 	\end{itemize}
 such that the following hold:
 \begin{enumerate}
 	\item $\bar{f}(x)=f(e ^{-x})$ for all sufficiently large $x>0$;
 	\item for every $n\in \mathbb{N}$, we have
 	\begin{equation*}
 		\bar{f}(z) - \left( c_0 e^{-\alpha_0 z} + \displaystyle\sum_{i= 1}^{n} p_i(z)e^{-\alpha_i z} \right)= o\left(  e^{-\alpha_n \text{Re} (z)}  \right) \text{ as }\text{Re} (z) \rightarrow +\infty \text{ in } \Omega.
 	\end{equation*}
 \end{enumerate}
 \end{df}

Note that the Dulac series\index{Dulac series} $T(f)$ is an asymptotic expansion of $\bar{f}$ as $\text{Re}(z)\rightarrow +\infty$ in $\Omega$; in particular, $T(f)$ is uniquely determined as a Dulac series\index{Dulac series}.

For example, if $f$ is a real analytic germ at 0 such that $f(0)=0$, then $f$ is almost regular\index{almost regular}: if $F(x)$ is the Taylor series of $f$ at 0, then $T(f) = F(e^{-x})$; in particular, $T(f)$ converges for such $f$.  However, for general almost regular\index{almost regular} germs $f$, the Dulac series\index{Dulac series} $T(f)$ need not converge.\bigskip

We can now state (without proof) the following:

\begin{fact}[Theorem 24.30\footnote{Transition maps are called ``monodromy maps'' there} of \cite{Ilyashenko:2008fk}] \label{fact:corresp} 
	Every transition map\index{transition map} near a hyperbolic\index{hyperbolic singularity} singularity of a planar real analytic vector field is almost regular\index{almost regular}.
\end{fact}

 
 \begin{prop} \label{ar-comp}
 	The set $\mathcal{A}$ of all almost regular\index{almost regular} germs at $0^+$ is closed under composition.
 \end{prop}

\begin{proof}[Sketch]
	Let $f,g \in \A$.  Since composition at $0^+$ corresponds to $\log$-composition in the logarithmic chart at $+\infty$, and since Dulac series\index{Dulac series} are closed under the latter, it suffices to show that for every standard quadratic domain\index{standard quadratic domain} $\Delta$, there is a standard quadratic domain\index{standard quadratic domain} $\Omega$ such that $(-\log \circ \bar g)(\Omega) \subseteq \Delta$.  The definition of almost regular\index{almost regular} implies that there exist $c,\alpha, C >0$ and a holomorphic $h:\Omega_C \into \CC$ such that $$\bar g(z) = ce^{-\alpha z}(1+h(z)) \quad\text{for } z \in \Omega_C$$ and $\lim_{\text{Re}(z) \to +\infty} h(z) = 0$. Therefore, $$(-\log \circ \bar g)(z) = -\log c + \alpha z - \log(1+h(z));$$ since $\log(1+h(z)) \to 0$ as $\text{Re}(z) \to +\infty$, the claim follows from Exercise \ref{dulac_series_comp}(2).
\end{proof}

Fact \ref{fact:corresp} and Proposition \ref{ar-comp} imply that, if $\xi$ is real analytic and has only hyperbolic\index{hyperbolic singularity} singularities, and if $\,\Gamma$ is a polycycle\index{cycle}\index{cycle} of $\xi$, then the germ at $\,0^+$ of the first-return map of $\,\Gamma$ is almost regular\index{almost regular}.  (I refer the reader to \cite{Speissegger:2018aa} for the definition of ``polycycle\index{cycle}\index{cycle}'' and its associated ``first-return map''.)
Therefore, the key to establishing Dulac's Problem for such a $\xi$ is the following:

\begin{theorem}[Theorem 24.29 of \cite{Ilyashenko:2008fk}] \label{ar_quasi} 	The set $\mathcal{A}$ of all almost regular\index{almost regular} germs is quasianalytic, that is, the map $T: \mathcal{A} \rightarrow \mathbb{T}$ is injective.
\end{theorem}

The proof of the theorem is based on the following consequence of the \textbf{Uniqueness Principle} (also stated without proof):

\begin{fact}[Lemma 24.37 of \cite{Ilyashenko:2008fk}] \label{UP} 	
	Let $\Omega$ be a standard quadratic domain\index{standard quadratic domain} and $f: \Omega \longrightarrow \mathbb{C}$ be holomorphic with a continuous extension to the boundary $\partial \Omega $. Assume also that
	\begin{enumerate}
		\item $ |f| \leq M$ on $\partial \Omega$, where $M\geq 0$;
		\item $f(z)=O\left(e^{\mu |z|}\right)$  for some $\mu > 0$ as $|z|\rightarrow \infty$ in $\Omega$;
		\item  $f(x)=o\left(e^{-\delta x}\right)$ as $x\rightarrow \infty$ in $\mathbb{R}_+$, for all $\delta > 0$.
	\end{enumerate}
Then $f=0$.
\end{fact}


\begin{proof}[of Theorem \ref{ar_quasi}]
	Let $f,g \in \A$ be such that $T(f) = T(g)$.  Then $f-g$ has a bounded holomorphic continuation on $\bar\Omega$, for some standard quadratic domain\index{standard quadratic domain} $\Omega$, and it is asymptotic to the series  $T(f-g) = Tf - Tg = 0$ as Re$(z) \to +\infty$.  This implies that $f-g$ satisfies assumptions 1--3 of Fact \ref{UP}; therefore $f=g$, which proves the theorem.
\end{proof}

\begin{exc}
	Let $f\in \mathcal{A}$, and assume that the fixed points of $f$ accumulate at $0$. Show that $f$ is the identity function.
\end{exc}

\section{Ilyashenko Algebras based on log monomials} \label{first_Ilyashenko_algebra}

As explained in \cite{Speissegger:2018aa} and in Section \ref{progression_sec}, the following question is closely related to Dulac's Problem:

\begin{question}
	Is the expansion $\RR_{\text{trans}}$ of the real field, generated by all transition maps\index{transition map} near elementary singularities\index{elementary singularity} of real analytic planar vector fields, o-minimal?
\end{question}

Since we restrict our attention in these notes to transition maps\index{transition map} near hyperbolic\index{hyperbolic singularity} singularities, and since the latter are almost regular\index{almost regular}, we consider the following related question:

\begin{question}
	Is the expansion $\RR_{\A}$ of the real field, generated by all almost regular\index{almost regular} germs, \hbox{o-minimal}?
\end{question}

All known methods for obtaining o-minimality of expansions of the real field require, at a minimum, that the expansion be generated by a quasianalytic algebra of germs---not just a quasianalytic group under composition such as $\A$.  It is easy to see that $\A$ is not closed under addition of germs; and it is not much harder to see that, if we close the set of Dulac series\index{Dulac series} under addition, multiplication and composition of transseries, then we obtain transseries whose support is of order type larger than $\omega$.

The goal of this section is to construct a Hardy field that contains $\mathcal{A}$ and is closed under composition (Theorem \ref{log-Ilyashenko_qaa} below).  As a first step, we need to make sense of what it means for a transseries of order type larger than $\omega$ to be the asymptotic expansion of a germ, which we do in the context of a quasianalytic algebra.  

Let $M$ be a linearly ordered multiplicative group (the group of \emph{monomials}) and $\Gs{\RR}{M}$ be the corresponding generalized series field \cite{MR1848569} consisting of all \emph{generalized series} $F = \sum_{m \in M} a_m m$ for which the \emph{support} $$\supp(F):= \set{m \in M:\ a_m \ne 0}$$ is reverse-well ordered.  Recall that a subset $S \subseteq \Gs{\RR}{M}$ is \emph{truncation closed} if, for every $F = \sum_{m \in M} a_m m \in S$ and every $n \in M$, the \emph{truncation of $F$ at $n$}, defined by
	$$F_n:= \sum_{m \ge n} a_m m,$$
also belongs to $S$.
Let $\mathcal{K}$ be an algebra of germs at $+\infty$ and $T: \mathcal{K} \longrightarrow \Gs{\RR}{M}$ an algebra homomorphism.
\begin{df}
	$(\mathcal{K},M,T)$ is a \emph{quasi-analytic asymptotic algebra}\index{qaa algebra|textbf}, or \emph{qaa algebra}\index{qaa algebra} for short, if
	\begin{enumerate}
		\item $T$ is injective and order-preserving, $T(\K)$ is truncation closed and $M \subseteq T(\K)$;
		\item the set $\M:= T^{-1}(M)$ is a \emph{scale}\index{scale|textbf}, which means by definition that, for distinct $m,n \in \M$, we have $m(t) = o\left(n(t)\right)$, as $t \to +\infty$, if and only if $m<n$;
		\item for every $f\in \mathcal{K}$ and $m\in \M$, we have
		$$
			f(t)-T^{-1}\left( (Tf)_{Tm}   \right)(t) = o\left(m(t)\right) \quad\text{as } t \to +\infty.
			$$
	\end{enumerate}
\end{df}

\noindent\textbf{Convention.} 	In all situations discussed in these notes, $M$ will consist of names of actual germs of functions at $+\infty$ and, for $m \in M$, the preimage $T^{-1}(m)$ will always be the germ that $m$ names.  We will therefore not explicitly distinguish between $M$ and $\M$, or between $m \in M$ and the germ named by $m$.

\begin{expl}
	Let $\N$ be the field of real meromorphic germs at $+\infty$, $M$ be the multiplicative group generated by the (name of the) germ of the identity function $x$, and $T:\N \into \Gs{\RR}{M}$ be the map that maps  $f \in \N$ to its Laurent series expansion at $+\infty$ in $1/x$ (in particular, it maps the identity function to $x$).  Then $T(\N)$ is exactly the set of all convergent Laurent series in $1/x$, which is truncation closed; all other qaa properties of $(\N,M,T)$ follow from this observation.
\end{expl}

Another well-known example is discussed in Section \ref{ranexp-hardy} below.  Our goal here is to construct a qaa field $\mathcal{F}$ that contains $\mathcal{A} \circ e^{-x}$.   Since we have to deal with divergent Dulac series\index{Dulac series} in this case, we need a stronger notion of scale\index{scale}.

\begin{df} \label{stq_scale}
	$M$ is a \emph{scale on standard quadratic domains}\index{scale on standard quadratic domains|textbf}\index{scale}\index{standard quadratic domain} if, for every $m\in M$ and every standard quadratic domain\index{standard quadratic domain} $\Omega$, $m$ has a holomorphic continuation $m_\Omega$ on $\Omega$ such that the following holds: for distinct $m,n \in M$, we have
	\begin{equation} \label{strong_scale}
		m_\Omega(z) = o(n_\Omega(z))\ \text{ or }\ n_\Omega(z) = o(m_\Omega(z)), \text{ as } \text{Re}(z)\rightarrow +\infty \text{ in }\Omega.
	\end{equation}
\end{df}

\begin{exc} \label{strong_scales}
	\begin{enumerate}
		\item Let $L$ \,be the multiplicative $\RR$-vector space of all products of the form $$\left(\log_{-1}\right)^{\alpha_{-1}} \left(\log_{0}\right)^{\alpha_{0}}\cdots \left(\log_{k}\right)^{\alpha_{k}},$$ where $k\geq -1$, $\alpha_i \in \mathbb{R}$ for each $i$, and $\log_k$ denotes the $k$-th compositional iterate of $\log$.  (So $\log_{-1}(z) = e^z$, $\log_0(z) = z$, etc.)  Show that $L$ is a scale\index{scale} on standard quadratic domains\index{scale on standard quadratic domains}\index{standard quadratic domain}.
		\item Define what it means for $M$ to be a scale\index{scale} on right half-planes contained in $\CC^+$, 	and show that $L$, as defined in Exercise 1, is not a scale\index{scale} on such right half-planes.  Is there a subset of $L$ that is a scale\index{scale} on right half-planes?
	\end{enumerate}
\end{exc}

Let $L$ be as in Exercise \ref{strong_scales}.  Note that every Dulac series\index{Dulac series} belongs to $\Gs{\RR}{L}$.  We now proceed to the construction of a qaa field $(\F,L,T)$ such that $\A \circ e^{-z}$ is contained in $\F$.  We omit detailed proofs, as they can be found in \cite{MR3744892}.

\paragraph{\textbf{Step $k=0$}} 

Let $\mathcal{A}_0$ be the set of all real germs $f$ at $+\infty$ that have a bounded holomorphic continuation $\bar f$ on some standard quadratic domain\index{standard quadratic domain} $\Omega$, and for which there exists a series
\begin{equation*}
	T_0f: = F(x)=\sum_{i= 0}^{\infty} a_i e^{-\alpha_i x}
\end{equation*}
with $a_i \in \RR$, $0 \le \alpha_0 < \alpha_1 < \cdots$ and $\lim_{i \to \infty} \alpha_i = +\infty$,  such that for each $n \in \NN$,
\begin{equation*}
	\bar f(z)-\displaystyle \sum_{i= 0}^{n} a_i e^{-\alpha_i z}= o\left(e^{-\alpha_n \text{Re}(z)} \right) \text{ as } \text{Re}(z)\rightarrow \infty \text{  in }\Omega.
\end{equation*}
Then $\mathcal{A}_0$ is an algebra and, by the Uniqueness Principle (Fact \ref{UP}), the map $T_0: \mathcal{A}_0 \longrightarrow \Gs{\RR}{\langle e^x\rangle}$ is injective, where we write $\langle e^x\rangle$ for the multiplicative $\RR$-vector space generated by $e^x$.  Since $\langle e^x\rangle$ is a strong scale\index{scale} on standard quadratic domains\index{scale on standard quadratic domains}\index{standard quadratic domain}, it follows that $(\A_0, \langle e^x\rangle, T_0)$ is a qaa algebra\index{qaa algebra}.

Finally, we let $\mathcal{F}_0$ be the fraction field of $\mathcal{A}_ 0$ and extend $T_0$ correspondingly; then $(\F_0, \langle e^x\rangle, T_0)$ is a qaa field.  Since only Dulac series\index{Dulac series} with constant coefficients belong to $\Gs{\RR}{\langle e^x\rangle}$, not all of $\A \circ e^{-x}$ is contained in $\F_0$.  The next step in our construction will remedy this situation.

\paragraph{\textbf{Step $k=1$}}

In this step of the construction, we aim to repeat the construction in Step 0, but with the constant coefficients $a_i$ replaced by germs in $\F_0$ slowed down logarithmically.
Thus, we set $$\mathcal{F}_1' = \mathcal{F}_0 \circ \log := \{f \circ \log:\ f \in \F_0\},$$ and we define $T_1':\F_1' \into \Gs{\RR}{\langle x \rangle}$ by $T_1'(f\circ \log )=(T_0f) \circ \log$.  All germs in  $\mathcal{F}_1'$ are polynomially bounded at $+\infty$ and have holomorphic continuations on every standard quadratic domain\index{standard quadratic domain}, and $\left(\F_1',\langle x \rangle,T_1'\right)$ is a qaa field. 

So we let $\mathcal{A}_1$ be the set of all real germs $f$ at $+\infty$ that have a bounded holomorphic continuation $\bar f$ on some standard quadratic domain\index{standard quadratic domain} $\Omega$, and for which there exists a series
\begin{equation*}
	S_1 f = F(x):= \sum_{i= 0}^{\infty} a_i e^{-\alpha_i x},
\end{equation*}
with $a_i \in \F_1'$, $0 \le \alpha_0 < \alpha_1 < \cdots$ and $\lim_{i \to \infty} \alpha_i = +\infty$,  such that for each $n \in \NN$,
\begin{equation*}
\bar f(z)-\displaystyle \sum_{i= 0}^{n} a_i(z) e^{-\alpha_i z}= o\left(e^{-\alpha_n \text{Re}(z)} \right) \text{ as } \text{Re}(z)\rightarrow \infty \text{  on }\Omega.
\end{equation*}
Then $\mathcal{A}_1$ is an algebra, and the Uniqueness Principle implies that $S_1$ is injective.
For $f \in \A_1$ with $S_1 f = \sum_{i= 0}^{\infty} a_i e^{-\alpha_i x}$, we set $$T_1 f:= \sum_{i= 0}^{\infty} T_1'(a_i) e^{-\alpha_i x} \quad\in \Gs{\RR}{\langle e^x,x\rangle}.$$  It follows from the injectivity of $T_1'$ and $S_1$ that $T_1$ is injective and, since $\left(\F_1',\langle x \rangle,T_1'\right)$ is a qaa field, that $\left( \mathcal{A}_1, L , T_1  \right)$ is a qaa algebra\index{qaa algebra}.
Finally, we let $\mathcal{F}_1$ be the fraction field of $\mathcal{A}_1$ and extend $T_1$ accordingly; then $(\F_1, \langle e^x,x\rangle, T_1)$ is a qaa field.  

Note that the field $\mathcal{F}_1$ contains $\mathcal{A} \circ e^{-x}$, as well as $\F_0$ and $\F_1'$.  Also, since the monomials $x$ and $e^x$ belong to the multiplicative $\RR$-vector space $L$, we can replace the monomial groups obtained so far by $L$ throughout, and we can iterate this construction by induction on $k$:

\paragraph{\textbf{Step $k>1$}}

Suppose that we have constructed qaa fields $\left( \mathcal{F}_i, L , T_i\right)$, for $i = 0, \dots, k-1$, as follows:
$$
\begin{matrix}
\RR & \xrightarrow{\text{(UP)}} & \begin{bmatrix} \F_0 \\ e^{-x} \circ (x) \end{bmatrix} \bigskip\\ 
& \swarrow \circ\log \swarrow &  \bigskip\\
\begin{bmatrix} \F_1' \\ e^{x} \circ (\log) \end{bmatrix} & \xrightarrow{\text{(UP)}} & \begin{bmatrix} \F_1 \\ e^{x} \circ (x,\log) \end{bmatrix} \bigskip\\
& \swarrow \circ\log \swarrow &  \bigskip\\
& \vdots & \bigskip\\
& \xrightarrow{\text{(UP)}} & \begin{bmatrix} \F_{k-2} \\ e^{x} \circ (x,\log, \dots, \log_{k-2}) \end{bmatrix} \bigskip\\
& \swarrow \circ\log \swarrow &  \bigskip\\
\begin{bmatrix} \F_{k-1}' \\ e^{x} \circ (\log, \dots, \log_{k-1}) \end{bmatrix} & \xrightarrow{\text{(UP)}} & \begin{bmatrix} \F_{k-1} \\ e^{x} \circ (x,\log, \dots, \log_{k-1}) \end{bmatrix} \\
\end{matrix}
$$
In this graphic, the $\xrightarrow{\text{(UP)}}$ arrows indicate the construction of a new qaa algebra\index{qaa algebra} using the Uniqueness Principle, with asymptotic expansions in powers of $e^x$ and coefficients in the field to the left of the arrow, resulting in the field to the right of the arrow.  The $\swarrow \circ\log \swarrow$ arrows indicate a logarithmic slow-down, and $e^x \circ (x, \dots, \log_i)$ indicate the generators of the multiplicative subspace of $L$ obtained at Stage $i$.  We assume that each $(\F_i,L,T_i)$ extends both $(\F_{i-1}, L, T_{i-1})$ and $(\F_i',L,T_i')$.

In this situation, we aim to repeat the construction in Step 0, with the constant coefficients $a_i$ there replaced by germs in $\F_{k-1}$ slowed down logarithmically.
Thus, we set $$\mathcal{F}_k' = \mathcal{F}_{k-1} \circ \log := \{f \circ \log:\ f \in \F_{k-1}\},$$ and we define $T_k':\F_k' \into \Gs{\RR}{L}$ by $T_k'(f\circ \log )=(T_{k-1}f) \circ \log$.  All germs in  $\mathcal{F}_k'$ are polynomially bounded at $+\infty$ and have holomorphic continuations on every standard quadratic domain\index{standard quadratic domain}, and $\left(\F_k',L,T_k'\right)$ is a qaa field. 

So we let $\mathcal{A}_k$ be the set of all real germs $f$ at $+\infty$ that have a bounded holomorphic continuation $\bar f$ on some standard quadratic domain\index{standard quadratic domain} $\Omega$, and for which there exists a series
\begin{equation*}
S_k f = F(x):= \sum_{i= 0}^{\infty} a_i e^{-\alpha_i x},
\end{equation*}
with $a_i \in \F_k'$, $0 \le \alpha_0 < \alpha_1 < \cdots$ and $\lim_{i \to \infty} \alpha_i = +\infty$,  such that for each $n \in \NN$,
\begin{equation*}
\bar f(z)-\displaystyle \sum_{i= 0}^{n} a_i(z) e^{-\alpha_i z}= o\left(e^{-\alpha_n \text{Re}(z)} \right) \text{ as } \text{Re}(z)\rightarrow \infty \text{  on }\Omega.
\end{equation*}
Then $\mathcal{A}_k$ is an algebra, and the Uniqueness Principle implies that $S_k$ is injective.
For $f \in \A_k$ with $S_k f = \sum_{i= 0}^{\infty} a_i e^{-\alpha_i x}$, we set $$T_k f:= \sum_{i= 0}^{\infty} T_k'(a_i) e^{-\alpha_i x} \quad\in \Gs{\RR}{L}.$$  It follows from the injectivity of $T_k'$ and $S_k$ that $T_k$ is injective and, since $\left(\F_k',L,T_k'\right)$ is a qaa field, that $\left( \mathcal{A}_k, L , T_k  \right)$ is a qaa algebra\index{qaa algebra}.
Finally, we let $\mathcal{F}_k$ be the fraction field of $\mathcal{A}_k$ and extend $T_k$ correspondingly; then $(\F_k, L, T_k)$ is a qaa field.  
\bigskip

Finally, we set
\begin{equation*}
	\mathcal{F}=\displaystyle \bigcup_{k\in \mathbb{N}} \mathcal{F}_k,
\end{equation*}
and we let $T$ be the unique common extension of all $T_k$ to $\mathcal{F}$.  We say that $\F$ is \textbf{closed under $\log$-composition} if, for any $f,g \in \F$ with $\lim_{t \to +\infty} g(t) = +\infty$, we have $f \circ \log \circ g \in \F$.

\begin{theorem}[Theorem 1.4 of \cite{MR3744892}] \label{log-Ilyashenko_qaa}
	\begin{enumerate}
		\item $\left( \mathcal{F}, L , T  \right)$ is a qaa field that contains $\A \circ e^{-x}$.
		\item $\mathcal{F}$ is a Hardy field and $T$ respects differentiation. 
		\item $\mathcal{F}$ is closed under log-composition and $T$ respects log-composition.
	\end{enumerate}
\end{theorem}

The proof of Part 1 of this theorem consists mainly in filling in the details in the construction above.  Parts 2 and 3 require considerable extra work, see \cite{MR3744892}.

This theorem is a first step towards completing the proof of Dulac's Problem.  Indeed, since $\F$ is closed under $\log$-composition, we obtain Dulac's Problem for real analytic vector fields on $\SS^2$ with only hyperbolic\index{hyperbolic singularity} singularities directly from this theorem.  

%

 \section{The Hardy field of \texorpdfstring{$\mathbb{R}_{\text{an,exp}}$}{R(an,exp)}} \label{ranexp-hardy}
 
 In this section, we give a description of the Hardy field $\H$ of the expansion $\Ranexp$ of the real field by all restricted analytic functions\index{restricted analytic function} and the exponential function.
 Recall from \cite{Dries:1994tw} that the theory $\TTanexp$ of $\Ranexp$  admits quantifier elimination and uniform axiomatization in the language $(\Lanexp,\log)$; that is, every function definable in $\Ranexp$ is piecewise given by $(\Lanexp,\log)$-terms.
 Moreover, both $\H$ and $\TT$ admit natural $\Lanexp$-structures $\Hanexp$ and $\TTanexp$, both of which are elementary extensions of $\Ranexp$.
 
 Our goal here is to construct $\H$ in a way similar to how one constructs $\TT$ (Theorem \ref{Hanexp-construction} below).  In the process, we also obtain an ordered field embedding $\Phi:\H \into \TT$ which will, in particular, imply that $\left(\H,\M,\Phi\right)$ is a qaa field, where $\M$ is the multiplicative group of all transmonomials.
 
 We start by constructing the subfield $\E$ of $\H$ of all germs defined by $\Lanexp$-terms.  To do so we define, by induction on $n \in \NN$, the subfield $\E_n$ of $\E$ of all germs defined by $\Lanexp$-terms of ``exponential height'' at most $n$.  We explain here the main points of the construction; detailed proofs can be found in Kaiser and Speissegger \cite{MR3934482}.
 
 For a convergent power series $F(x)\in \Pc{R}{x}$, with $x=(x_1, \ldots , x_n)$, we let $SF$ denote  the germ at $0 \in \RR^n$ of the function defined by the sum of $F$.

\paragraph{\textbf{Step $n=0$}}

For the single variable $x$, we set
\begin{equation*}
	\mathcal{E}_0 := \left\{ x^m \cdot (SF)\left( \frac{1}{x}\right):\ m\in \mathbb{Z},\ F(x) \in \Pc{R}{x}    \right\}
\end{equation*}
and, for $f= x^m (SF)\left(  \frac{1}{x}  \right) \in \E_0$, we set $$\Psi_0(f):= x^m F\left(  \frac{1}{x}  \right),$$ a Laurent series in $\frac1x$.  Then $\E_0$ is a field, the map $\Psi_0$ is injective and $\left(   \E_0, M_0, \Psi_0  \right)$ is a qaa algebra\index{qaa algebra} (because $\Pc{R}{x}$ is truncation closed), where $M_0$ is the multiplicative group of monomials $\{ x^k: k\in \mathbb{Z} \}$.  

To set matters up for the inductive construction below, we also introduce the following subsets of $M_0$ and $\E_0$:
\begin{align*}
	PM_0 :=& \set{ x^k: k\neq 0 }, \\
	P\E_0	:=& \set{  f\in \mathcal{E}_0, \space \sup(\Phi_0 f)\subseteq PM_0  },\\
	PM_0^\infty:=& \set{ x^k: k>0   },  \\
	P\E_0^\infty:=& \set{ f\in \mathcal{E}_0: \supp(\Phi_0 f)\subseteq PM_0^\infty   }.
\end{align*}
Note that $M_0 = \{1\} \cup PM_0$ and $\E_0 = \RR \oplus P\E_0$, and that $m \in PM_0$ if and only if either $m \in PM_0^\infty$ or $\frac1m \in PM_0^\infty$. 

 From now on, we call a germ $f$ at $+\infty$ \emph{large} if $\lim_{t\rightarrow \infty} f(t)= \pm \infty $, and \emph{small} if $\,\lim_{t\rightarrow \infty} f(t)= 0$.  Thus, $PM_0^\infty$ is the set of all large monomials in $M_0$, and we call $P\E_0^\infty$ the set of all \emph{purely infinite}\index{purely infinite|textbf} germs in $\E_0$.


\paragraph{\textbf{Step $n>0$}}

Assume that, for each $i<n$, $\mathcal{E}_i$ is a  subalgebra of $\mathcal{H}$, $M_i$ is a  multiplicative subgroup of $\E_i$ and $\Phi_i:\E_i \into \TT$ is an injective algebra homomorphism such that, for $m \in M_i$, the series $\Phi_i(m)$ is a transmonomial.  Assume also that each $(\E_i,M_i,\Phi_i)$ is a qaa algebra\index{qaa algebra} that extends $(\E_{i-1},M_{i-1},\Phi_{i-1})$, if $i > 0$, and that there is a subset $PM_i^\infty \subseteq M_i \setminus M_{i-1}$ of large monomials such that every $m \in M_i$ is of the form $m = m_0 \cdots m_i$, with either $m_j \in PM_j^\infty \cup \{1\}$ or $1/m_j \in PM_j^\infty \cup \{1\}$ for each $j$.
Then we let $$P\E_i^\infty:= \set{f \in \E_i:\ \supp(\Phi_i f) \subseteq PM_i^\infty}$$ be the set of \emph{purely infinite}\index{purely infinite} germs in $\E_i$ of \emph{exponential height} $i$, for $i < n$, and we define
\begin{align*}
PM_n :=& \{ \exp \circ f: f\in P\E_{n-1}^\infty  \}, \\
M_{n}	:=& \{ m_1\cdot m_2:  m_1\in PM_n\cup \{ 1\}, \space m_2 \in  M_{n-1} \cup \{1\}  \}
\end{align*}
to be the set of all \emph{pure} monomials of \emph{exponential height} $n$, and the set of all monomials of \emph{exponential height} at most $n$, respectively.  Then $M_n \subseteq \H$, and we define
\begin{align*}
	\E_n:= \{ (SF)(m_1, \dots, m_k,n_1, \dots, n_l):\ F\in \Pc{R}{x_1, \dots, x_k}[y_1, \dots , y_l], \\
	m_1, \ldots, m_k \in M_n \text{ are small and } n_1, \ldots, n_l\in M_n \text{ are large}\}.
\end{align*}

\begin{prop}[Property (E3)$_n$ of \cite{MR3934482}] \label{as_expansion}
	For each $f\in \mathcal{E}_n$, there exists a unique generalized series $\Phi_n(f) = \sum a_m m \in \Gs{\RR}{M_n}$ that converges absolutely to $f$ on some interval $(a, +\infty)$, in the following sense: for every $x > a$ and $\epsilon > 0$, there exists a finite $I \subseteq \supp(\Phi_n(f))$ such that, for every finite $I' \subseteq \supp(\Phi_n(f))$ with $I \subseteq I'$, we have $\left|f(x) - \sum_{m \in I'} a_m m\right| < \epsilon$.
\end{prop}

In light of this proposition, we call $$\text{lm}(f) := \max\supp(\Phi_n f) \in M_n$$ the \emph{leading monomial} of $f$.  It follows from the convergence of $\Phi_n(f)$ that $(\E_n, M_n,\Phi_n)$ is a qaa algebra\index{qaa algebra}.  Moreover, by induction on $i$, we obtain that $(\E_n,M_n,\Phi_n)$ extends $(E_i,M_i,\Phi_i)$ for $\,i < n$.
Finally, we set
 \begin{equation*}
 PM_n^\infty	:= \set{ m\in PM_n:\  m \text{ is large}  };
 \end{equation*}
then every $m \in M_n$ is of the form $m = m_0 \cdots m_n$, with either $m_j \in PM_j^\infty \cup \{1\}$ or $1/m_j \in PM_j^\infty \cup \{1\}$ for each $j$.\bigskip

This finishes the inductive construction of the qaa algebras\index{qaa algebra} $\left(   \mathcal{E}_0, M_0, \Phi_0  \right) \subseteq \left(   \mathcal{E}_1, M_1, \Phi_1  \right) \subseteq \cdots$, and we set
\begin{equation*}
	\mathcal{E} := \bigcup_{n=0}^\infty \mathcal{E}_n, \quad M := \bigcup_{n=0}^\infty M_n
 \end{equation*}
and let $\Phi:\E \into \Gs{\RR}{M}$ be the unique common extension of all $\Phi_n$.  Then $(\E,M,\Phi)$ is a qaa algebra\index{qaa algebra}, and it follows from the construction that $\Phi(\E) \subseteq \TT$ and that every $f \in \E$ is the germ at $+\infty$ defined by some $\Lanexp$-term.

For $f\in \mathcal{E} $, the \emph{exponential height} $\eh(f)$ is defined as $$\eh(f):=\min \{ n\in \mathbb{N}:\ f\in \mathcal{E}_n  \}.$$  Finally setting, for each $n$, $$P\E_n:= \set{m \cdot f:\ f \in P\E_n^\infty,\, m \in PM_n},$$ we obtain:

\begin{prop}[Lemma 2.6 of \cite{MR3934482}] \label{exp_direct_sum}
	Each $P\E_n$ is an $\RR$-vector space, and as $\mathbb{R}$-vector spaces, we have $$\E = \RR \oplus \bigoplus_{n=0}^\infty P\E_n.$$
\end{prop}

\begin{exc}\label{E_exc}
	\begin{enumerate}
		\item Show that each $\E_n$, and hence $\E$, is a field.
		\item Let $f \in \E$.  Show that $f \circ \exp \in \E$.
	\end{enumerate}
\end{exc}

\begin{rmk}
	In general, we cannot say that $\eh(g\circ f)=\eh(g)+\eh(f)$: take, for instance, $f(x)=e^x$ and $g(x)=x+e^{-x}$, both of which have exponential height 1.  However, the composition $(f\circ g)(x)=e^x e^{e^{-x}}$ has exponential height 1 as well, because we can replace the outer $\exp$ in the expression $e^{e^{-x}}$ by the Taylor expansion of $\exp$ at $0$ (a convergent power series).
\end{rmk}

The next proposition shows, however, that $\eh$ is well behaved under composition in some special cases: set $P\E:= \bigcup_{n=0}^\infty P\E_n$ and $P\E^\infty:= \bigcup_{n=0}^\infty P\E_n^\infty$.

\begin{prop}[Corollary 2.11(1) of \cite{MR3934482}] \label{eh_under_comp}
	Let $f\in \mathcal{E}$ and $g\in P\E^\infty$ be such that $g$ is positive. Then
	\begin{enumerate}
		\item $\eh(f\circ g)= \eh(f) + \eh(g)$;
		\item if also $f\in P\E$, then $f\circ g \in P\E$.
	\end{enumerate}
\end{prop}
To obtain a description of all germs in $\H$ along similar lines, we use the following observation:

\begin{lem} \label{compose_with_log}
	Let $f\in \E$ be large and positive.  Then there exists $g\in \E$ such that $\log \circ f= g\circ \log $.
\end{lem}
\begin{proof}
	We have $\Phi(f)=a\cdot m \cdot (1+\varepsilon)$, with $m \in M$ and $\supp(\varepsilon)$ consisting of only small monomials in $M$.  Since $(\E,M,\Phi)$ is a qaa field, there exists a small $h\in \E$ such that $\Phi(h)=\varepsilon$ and, hence, $f=a\cdot m \cdot (1+ h)$.
	Therefore,
	\begin{equation*}
		\log f = \log a + \log m + L(h),
	\end{equation*}
	where $L(x)$ is the Taylor expansion of $\log (1+x)$ at 0.  So $L(h) \circ \exp \in \E$ by Exercise \ref{E_exc}(2), and it suffices to assume that $m \ne 1$ and show that $\log m = g\circ\log$ for some $g \in \E$.  If $m = e^h$ for some $h \in P\E^\infty$, then $\log m = h$ and we take $g = h\circ\exp$ in this case.  Otherwise $m \in PM_0$, that is, $m = x^k$ for some nonzero $k \in \ZZ$, and we take $g = kx$ in this case.
\end{proof}

Using the previous lemma and induction on $(\Lanexp,\log)$-terms, we now get:

\begin{theorem}[Proposition 2.14 of \cite{MR3934482}] \label{Hanexp-construction}
	$$\H=\bigcup_{k\in \mathbb{N}}^\infty \mathcal{E} \circ \log_k.$$
\end{theorem}

For $k \in \NN$, the triple $\left(\E\circ\log_k,M \circ\log_k,\Phi^k\right)$ is a qaa field, where $\Phi^k:\E\circ\log_k \into \Gs{\RR}{M\circ\log_k}$ is defined as
$$\Phi^k(f\circ\log_k):= \Phi(f)\circ\log_k.$$
It follows from Exercise \ref{E_exc}(2) that the qaa field $\bigl(\E\circ\log_{k+1},M \circ\log_{k+1},\Phi^{k+1}\bigr)$ extends $\bigl(\E\circ\log_k,M \circ\log_k,\Phi^k\bigr)$, for each $k$.  Thus, we let
$$\la := \bigcup_{k=0}^\infty M\circ\log_k$$ 
be the set of \emph{convergent transmonomials}, and we denote again by $\Phi$ the unique common extension of each $\Phi^k$ to $\H$.  We call $\Phi(\H)$ the set of \emph{convergent transseries}.  

\begin{rmk}
	\begin{enumerate}
		\item Let $N \subseteq \H$ be a multiplicative subgroup.  We denote by $\Pc{R}{N}$ the subfield of all absolutely convergent series in $\Gs{\RR}{N}$ and, for $F \in \Pc{R}{N}$, we denote by $S F$ the germ at $+\infty$ defined by the sum of $F$.  We denote by $\S(N)$ the field of all such germs, and we let $T_N:\S(N) \into \Pc{R}{N}$ be the inverse of the map $S$.  Then $(\S(N),N,T_N)$ is a qaa field.
		\item The triple $(\H,\la,\Phi)$ is a qaa field, and the qaa field $(\F,L,T)$, constructed in Section \ref{first_Ilyashenko_algebra}, does not extend $(\H,\la,\Phi)$.
	\end{enumerate}
\end{rmk}

For $f\in \H$, we define the \emph{exponential height} $\eh(f)$ as follows: pick the least $k\in \mathbb{N}$ such that $f\in \mathcal{E} \circ \log_k$, and set $$\eh(f):=  \eh(f \circ \exp_k)-k.$$
This definition extends the definition of $\eh(f)$, given earlier for $f \in \E$, to all of $\H$.  

\begin{cor}[Corollary 2.16(1) in \cite{MR3934482}]\label{eh_additivity}
	Let $f \in \H$.  Then $\,\eh(f \circ\exp) = \eh(f)+1$ and $\,\eh(f\circ\log) = \eh(f)-1$.
\end{cor}

\begin{proof}
	This follows from Proposition \ref{eh_under_comp}.
\end{proof}

\section{One variable holomorphic continuations} \label{special_continuations}

In this section, we study holomorphic continuations of power functions, $\exp$ and $\log$ in a way that will, subsequently, inspire descriptions of holomorphic continuations of all germs definable in $\Ranexp$.  We work on the Riemann surface of the logarithm
\begin{equation*}
	\mathbb{L}:=(0,\infty)\times \mathbb{R},
\end{equation*}
with the usual covering map $\pi : \mathbb{L} \longrightarrow \mathbb{C}\setminus \{ 0\}$
defined by $\pi(r,\theta)=re^{i\theta}$. We call $|(r,\theta)|=r$ the \emph{modulus} and $\arg((r,\theta))=\theta$ the \emph{argument} of $(r,\theta) \in \LL$.  The \emph{logarithmic chart} of $\LL$ is the map Log$:\LL \into \CC$ defined by
\begin{equation*}
	x  \mapsto  \log |x|+ i \arg x.
\end{equation*}
This map is bijective, and its inverse is denoted by $\text{Exp}: \mathbb{C}\longrightarrow \mathbb{L}$.  We also set, for $x,y \in \LL$,
\begin{equation*}
	d(x,y):= \max \{ |  |x|-|y|  |, |\arg x- \arg y|   \}
\end{equation*}
and, for $s>0$,
\begin{equation*}
	B(x,s):=\{ y \in \mathbb{L}:  \space d(x,y)<s   \}.
\end{equation*}

\begin{rmk} $\space$
	\begin{enumerate}
	\item	One drawback of $\mathbb{L}$ is that addition does not extend globally on $\mathbb{L}$. However, the map Log	gives $\mathbb{L}$ the structure of a holomorphic manifold, thereby giving meaning to the term ``holomorphic function'' on $\mathbb{L}$.
	\item	Since 
	$\pi = \exp \circ\, \text{Log}$, one might simply work in the logarithmic chart on $\mathbb{C}$ instead of in $\mathbb{L}$. However, describing the continuation properties of functions in the logarithmic chart really means describing the continuation properties of their compositions with 
	$\log$, which is not what we want in the end. On the other hand, we do need to work in the logarithmic chart of 
	$\mathbb{C}$ whenever we have to compute  derivatives of functions on $\mathbb{L}$.
	\item While $\mathbb{L}$ and 
	Log
	are clearly definable in $\Ranexp$, the projection $\pi$ is not; indeed, any restriction of $\pi$ to a domain in $\mathbb{L}$ on which $\arg
	x$ is unbounded is not definable.
	\end{enumerate}
\end{rmk}

\begin{expl}[Holomorphic continuations of power functions]	\label{power_ext}
	 For a real $r>0$, we define the \emph{power function} $\mathfrak{p}_r :  \mathbb{L}\longrightarrow  \mathbb{L}$ by
	\begin{equation*}
	(s,\theta)  \mapsto  (s^r, r\theta)
	\end{equation*}
	and the \emph{scalar multiplication} $\mathfrak{m}_r :  \mathbb{L}\longrightarrow  \mathbb{L}$ by
	\begin{equation*}
	(s,\theta)  \mapsto  (s\cdot r, \theta).
	\end{equation*}
	Both continuations are definable and injective, and we denote by $m_r$ and $p_r$ the germs at $+\infty$ of their restrictions to $\RR$.
\end{expl}

\begin{exc} \label{power_ext_hol}
	Show that $\p_r$ and $\m_r$ are biholomorphic, and compute their derivatives.
\end{exc}

For $a>0$, we define the \emph{half-plane} (or \emph{$\log$-disk})
	\begin{equation*}
		H_\mathbb{L} (a) := \{ x\in \mathbb{L}: \space |x|>a   \}
	\end{equation*}
	and the \emph{strip} (or \emph{$\log$-sector})
	\begin{equation*}
		S_\mathbb{L} (a) := \{ x\in \mathbb{L}: \space |\arg x|<a   \}.
	\end{equation*}
Note that the restriction
\begin{equation*}
	\pi_0 := \pi \lvert_{S_\mathbb{L} (\pi)} : S_\mathbb{L} (\pi) \longrightarrow \mathbb{C} \setminus (-\infty,0]
\end{equation*}
is biholomorphic and definable.

\begin{expl}[Holomorphic continuations of $\log$ and $\exp$] \label{log_exp_ext}
	With $\log$ denoting the standard branch of the logarithm on $\mathbb{C} \setminus (-\infty,0]$, we have 
	\begin{equation*}
		\text{Log}(x)= \log (\pi(x)), \text{ for }x\in {S_\mathbb{L} (\pi)}.
	\end{equation*}
	So we define $\mathfrak{log}: \mathbb{L}\setminus (0,1)\longrightarrow {S_\mathbb{L} (\pi)}$ as $$\mathfrak{log}(x):= \pi_0^{-1}(\text{Log}(x))$$ and, since $\mathfrak{log}$ is bijective, we set $\mathfrak{exp}:=\mathfrak{log}^{-1}$. In particular, note that
	\begin{equation*}
		\mathfrak{log}(H_\mathbb{L} (1))=S_\mathbb{L} \left(\frac{\pi}{2}\right).
	\end{equation*}
\end{expl}

\begin{exc} \label{log_ext_hol}
	Show that $\mathfrak{log}$ and $\mathfrak{exp}$ are holomorphic, and compute their derivatives.
\end{exc}

Many other holomorphic continuations are obtained from the next observation.

\begin{lem}[Lemma 3.1 of \cite{MR3934482}] \label{ps_ext}
	Let $U\subseteq \mathbb{C}\setminus \{ 0 \}$ be a domain and $f: U \longrightarrow \mathbb{C}\setminus \{ 0 \}$ be holomorphic, and assume that $\pi^{-1}(U)$ is simply connected. Then $f$ lifts to a unique holomorphic $\mathfrak{f}: \pi^{-1}(U) \longrightarrow \mathbb{L}$ such that $f\circ \pi = \pi \circ \mathfrak{f}$.
\end{lem}

\begin{proof}
	Note that $\exp(\text{Log})(\pi^{-1}(U)) = U$ and that $V:= \text{Log}(\pi^{-1}(U))$ is a simply connected domain in $\CC$.  By assumption, both $f \circ \exp:V \into \CC\setminus\{0\}$ and $1/f \circ \exp:V \into \CC\setminus\{0\}$ are holomorphic, so by \cite[Theorem 13.11]{Rudin:1987fk}, there exists a holomorphic $g:V \into \CC$ such that $f \circ \exp = \exp \circ g$.  Now define $\f:= \text{Exp} \circ g \circ \text{Log}$; since $\pi \circ \text{Ex}p = \exp$ and $\exp \circ \text{Log} = \pi$, it follows that $f \circ \pi = \pi \circ \f$.
\end{proof}

\begin{expl}[arising from the lemma] \label{ps_expls}
	\begin{enumerate}
		\item $f\in \mathbb{C}\left[X, \frac{1}{X}\right]$ and $U=D(a)$, where $a>0$ is such that $Z(f):=\{ z\in \mathbb{C}: f(z)=0   \} \subseteq B_a(0):= \set{z \in \CC:\ |z|<a}$ and 
		\begin{equation*}
			D(a):= \{ z\in \mathbb{C}: |z|>a  \}.
		\end{equation*}
		\item For $a\in \mathbb{R}$, the injective map $t_a: D(|a|)\longrightarrow \mathbb{C}\setminus \{  0 \}$ defined by $t_a(z):= z+a$. Note that, in this case, the corresponding lifting even extends to a biholomorphic map
		\begin{equation}
			\mathfrak{t}_a : \mathbb{L} \setminus \pi^{-1}(-a) \longrightarrow \mathbb{L} \setminus \pi^{-1}(a)
		\end{equation}
		with compositional inverse $\mathfrak{t}_{-a}$.
		\item $f\in \mathbb{R}\{X \}$ is nonzero, and $a>0$ sufficiently small such that $F(z)\neq 0$ for $z\in U : = B_a(0)\setminus \{ 0 \}$. In this situation, if $f(0)=0,$ then
		\begin{equation*}
			|\mathfrak{f}(x)|\rightarrow 0 \text{ as } |x|\rightarrow 0,
		\end{equation*}
		while, if $f(0)=a\neq 0$, then 
		\begin{equation*}
			d ( \mathfrak{f}(x), a  ) \rightarrow 0 \text{ as } |x|\rightarrow 0.
		\end{equation*}
	\end{enumerate}
	These holomorphic continuations are not all definable. For instance, the translation $\mathfrak{t}_a$ is not definable because, for example, it maps the line $|x|= 2a$ to the infinitely oscillating curve $\pi^{-1}(C)$, where $C$ is the circle in $\CC$ of center $a$ and radius $2a$.
\end{expl}

Next, we describe the images of certain types of domains under these continuations.

\begin{df}
	A set $U\subseteq \mathbb{L}$ is a \emph{real domain} if\index{real domain|textbf} there exist $a>0$ and a continuous function $h: (a, \infty)\longrightarrow (0, +\infty) $ such that 
	\begin{equation*}
		U= \{ z\in H_{\mathbb{L}}(a):  \space |\arg  z|< h(|z|)  \}.
	\end{equation*}
	In this situation, we also write $U= U_h$.
\end{df}
The real domain\index{real domain} $U_h$ is definable if and only if $h$ is definable. Every real domain\index{real domain} is simply connected.

\begin{expl} \label{real_dom_expls}
	\begin{enumerate}
		\item For $a>0$, the strip $S_\mathbb{L}(a)$ is a definable real domain\index{real domain}, while the half-plane $H_\mathbb{L}(a)$ is definable, but is not a real domain\index{real domain}. 
		\item A \emph{standard power domain}\index{standard power domain|textbf} is a set of the form $U^\varepsilon_C= \pi_0^{-1}\left(\Omega_C^\varepsilon\right)$, where
		\begin{equation*}
			\Omega_C^\varepsilon := \set{ z+C(1+z)^\varepsilon : \text{Re}(z)>0  }
		\end{equation*}
		for some $C>0$ and $\varepsilon \in (0,1)$.
		\item A \emph{strictly real domain}\index{strictly real domain|textbf}\index{real domain} is a set $U=\pi_0^{-1}(\Omega_h)$ where $a>0$, $h: (a, \infty)\longrightarrow (0, +\infty) $ is continuous and
		\begin{equation*}
			\Omega_h:= \set{ z\in \mathbb{C}: \text{Re}(z) > a,\  |\text{Im}( z)|< h(\text{Re} (z))  }.
		\end{equation*}
	\end{enumerate}
\end{expl}

\begin{df}
	Two sets $X,Y\subseteq \mathbb{L} $ are called \emph{equivalent at}\index{equivalent at infinity|textbf} $\infty $, if there exists $R>0$ such that $X\cap H_\mathbb{L} (R)= Y\cap H_\mathbb{L} (R)$. The corresponding equivalence classes are called the \emph{germs at} $\infty$ of subsets of $\mathbb{L}$.
	
	Thus, for $h\in \mathcal{H}_{>0}$, we denote by $U_h$ the germ at $\infty$ of any real domain\index{real domain} $U_g$  such that $g$ is a representative of $h$.
	If $g,h\in \mathcal{H}_{>0}$ are such that $g<h$ and $U_h$ is strictly real, then $U_g$ is strictly real. So we set
	\begin{equation*}
		\mathcal{H}_{\text{sr}}:= \{ h\in  \mathcal{H}_{>0}  : \space U_h \text{ is strictly real} \},
	\end{equation*}
	a downward closed subset of $ \mathcal{H}_{>0}$.  Note that $h < \frac\pi2$ if $h \in \H_{\text{sr}}$.
\end{df}

\begin{exc} \label{nu-compute}
	Let $a>0$ and $h:(a,\infty) \into (0,\infty)$ be continuous, and let $r>0$.
	\begin{enumerate}
		\item Show that $\m_r(U_h) = U_{h \circ m_r}$ and $\p_r(U_h) = U_{m_r \circ h\circ p_{1/r}}$.
		\item Define $\rho_{\log}(h) := \sqrt{\log^2 + h^2}$ and $\theta_{\log}(h):= \arctan(h/\log)$,  and assume that $\rho_{\log}(h)$ is ultimately injective (note that this is the case if $h$ is definable).  Show that $$\mathfrak{log}(U_h) = U_{\theta_{\log}(h) \circ \left(\rho_{\log}(h)\right)^{-1}}.$$
	\end{enumerate}
\end{exc}

Setting $E:= \{ \log, \exp  \} \cup  \{  p_r: r>0  \} \cup \{ m_r: r>0  \}$, we get:

\begin{lem}\label{lemma:prmrexplog-realdomains}
	There are functions
	\begin{align*}
	\nu_{p_r}, \nu _ {m_r} &:  \mathcal{H}_{>0}   \longrightarrow  \mathcal{H}_{>0},& \text{ for } r>0, \\
	\nu _ {\log}&:  \mathcal{H}_{>0}   \longrightarrow  \mathcal{H}_{\text{sr}},&  \\
	\nu _ {\exp}&:  \mathcal{H}_{\text{sr}}   \longrightarrow  \mathcal{H}_{>0},&
	\end{align*}
	such that, for $w\in E$ and its holomorphic continuation $\mathfrak w$ on $\LL$, and for all $h$ in the domain of $\nu_w$, we have
	$
	\,\mathfrak{w}(U_h)= U_ {\nu_w(h)}.
	$
\end{lem}

\begin{proof}
	By Exercise \ref{nu-compute}; note that $\theta_{\log}(h) \circ \left(\rho_{\log}(h)\right)^{-1} \in \H_{\text{sr}}$ for every $h \in \H_{>0}$.
\end{proof}

In other words, we have:

	\begin{enumerate}
	\item For $r>0$, the maps $\mathfrak{p}_r$ and $\mathfrak{m}_r$ map (definable) real domains\index{real domain} to (definable) real domains\index{real domain}.
	\item $\mathfrak{log}$ maps (definable) real domains\index{real domain} to (definable) strictly real domains\index{strictly real domain}\index{real domain}.
	\item $\mathfrak{exp}$ maps (definable) strictly real domains\index{strictly real domain}\index{real domain} to (definable) real domains\index{real domain}.
	\end{enumerate}

The assignment $w \mapsto \nu_w$ is well behaved under composition: 
let $E^\circ$ be the set of finite compositions of germs in $E$.

\begin{lem} \label{comp_germs}
	For each $w\in E^\circ$, there exist downward closed subsets $\mathcal{H}_1(w)$ and $\mathcal{H}_2(w)$ of $\mathcal{H}_{>0}$ and an order-preserving bijection $\nu_w : \mathcal{H}_1(w) \longrightarrow \mathcal{H}_2(w)$ such that
	$$ \mathfrak{w}(U_h)= U_ {\nu_w(h)}, $$
	where $\mathfrak w$ is a maximal holomorphic continuation of $w$ in $\,\LL$ and $h\in\mathcal{H}_1(w)$. Moreover, for $v,w\in E^\circ$ we have, as germs at $0^+$, that
	$$\nu_ {v\circ w}= \nu_v \circ \nu_ w.$$
\end{lem}

\begin{proof}
	Given $v,w\in E $ and sufficiently small $h\in \mathcal{H}_{>0} $ we have, by definition, that
	$$ (\mathfrak{v} \circ \mathfrak{w} )(U_h)= U_{\nu_v(\nu_w(h))}.   $$  Thus, the lemma follows by induction on the compositional length of $w$; we leave the details (including making sense of ``maximal holomorphic continuation in $\LL$'') as an exercise.
\end{proof}

Note that Lemma \ref{comp_germs} is false, if we replace $E^\circ$ with the set
\begin{equation*}
	\mathcal{I}:= \{ h\in \mathcal{H} : \space \displaystyle \lim_ {t\rightarrow +\infty} h(t)= +\infty   \} 
\end{equation*}
of all \emph{infinitely increasing germs}, as the next exercise shows.

\begin{exc}
	Let $a > 0$.  Find an explicit definable real domain\index{real domain} $\Omega$ such that  $\mathfrak{t}_a(\Omega)$ is a domain that is neither real nor definable.
\end{exc}

\section{Angular level and the Continuation Theorem} \label{ang_level}

Next, we introduce a rough measure of size of a definable real domain\index{real domain} $U_h$ based on the level of its boundary function $h \in \H_{>0}$.
Recall that, for two germs $h_1$ and $h_2$ at $+\infty$, we write $$h_1 \sim h_2 \quad\text{ if and only if }\quad \frac{h_1(t)}{h_{2}(t)}\rightarrow 1 \text{ as } t\rightarrow +\infty.$$
According to the Theorem in Marker and Miller \cite{Marker:1997kn}, every germ $h\in \mathcal{I}$ \emph{has level}; that is, there exist $k,l\in \mathbb{Z}$ such that
	$$\log_l \circ h \sim \log_{l-k}.$$
In this case, $k$ is unique and is called the \emph{level} of $h$.
We extend this notion of level to all of $\mathcal{H}_{>0}$ by defining
\begin{align*}
\mathcal{B}:= & \mathcal{H}_{>0} \setminus \mathcal{I},\\
\mathcal{D}:= & \set{ \frac{1}{h}: h\in \mathcal{I}   },
\end{align*}
and by setting, for $h\in \B$, $$\text{level}(h):= \begin{cases}
	\text{level}\left(\frac{1}{h}\right) &\text{if } h \in \D,\\
	-\infty &\text{if } h\in \mathcal{B}\setminus \mathcal{D}.
	\end{cases}$$

\begin{prop}[Proposition 4.2 in \cite{MR3934482}]\label{prop:levelproperties}
	Let $f,g\in \mathcal{H}_{>0}$.
	\begin{enumerate}
		\item If $f,g\in \mathcal{I}$ and $f\leq g$, then $\level (f)\leq \level(g)$.
		\item If $f,g\in \mathcal{B}$ and $f\leq g$, then $\level (f)\geq \level(g)$.
		\item	If $g\in \mathcal{I}$, then $\level (f\circ g)=\level(f)+ \level(g)$.
		\item $\level(fg)\leq \max\{ \level (f),\level (g)  \}$, and equality holds whenever $\level(f)\neq \level (g)$.
	\end{enumerate}
\end{prop}

\begin{proof}
	These are straightforward consequences of the Proposition in \cite[p. 2]{Marker:1997kn}.
\end{proof}

\begin{exc} \label{compare_level_and_eh}
	For $f\in \mathcal{I}$, show that $\level (f)=\eh(\text{lm}(f))\leq\eh(f)$.
\end{exc}

Given $f\in \mathcal{H}_{>0}$ and a germ $w \in E^\circ$, how do the levels of $f$ and of $\nu_w (f)$ compare?  

\begin{exc}
	Let $w=p_r$ or $w=m_r$, for some $r>0$.  Show that $\level(\nu_{w} (f)) = \level (f)$.
\end{exc}

The case of $f = \log$ is a bit trickier, but also crucial in what follows:

\begin{lem}[Lemma 4.6 in \cite{MR3934482}] \label{lemma:nulog}
	For $f\in \mathcal{D}\cdot \log$, there exists $u\in \mathcal{H}_{>0}$ such that $u\sim 1$ and
	\begin{equation*}
		\nu_{\log} (f) \sim \frac{f}{\log}\circ e^{xu}.
	\end{equation*}
\end{lem}

\begin{proof}
	For the proof, set $\rho:= \rho(f)=\sqrt{\log^2+ f^2}$ and $\theta:=\theta(f)=\arctan \left(\frac{f}{\log}\right)$; then $\nu_{\log}(f) = \theta \circ \rho^{-1}$ by Exercise \ref{nu-compute}.
	Since $\frac{f}{\log}\in \mathcal{D}$ and $\arctan (x)=x+o(x)$ as $x\rightarrow 0$, we get
	\begin{equation*}
		\theta \sim \frac{f}{\log} \text{ and } \rho \sim \log.
	\end{equation*}
	So there exists $v\in \mathcal{H}_{>0}$ such that $v \sim 1$ and $\rho=v\cdot \log$. Composing on the right with $\rho^{-1}$, we get
	\begin{equation*}
		x=(\log \circ \rho^{-1})\cdot \frac{1}{u}
	\end{equation*}
	 So $\rho^{-1}= e^{xu}$; it follows from the above that $$\nu_{\log}(f)=\theta \circ \rho^{-1} \sim \frac{f}{\log}\circ \rho^{-1}=\frac{f}{\log}\circ e^{xu},$$ as claimed.
\end{proof}

\begin{cor}\label{cor:levelnulog}
	For $f\in \mathcal{H}_{>0}$, we have
	\begin{equation*}
		\level \left(\nu_{\log} (f)\right)= \begin{cases}
		\level\left(\frac{f}{\log}\right) + 1 & \text{if } f\in \mathcal{D}\cdot \log, \\
		-\infty & \text{otherwise.}
		\end{cases}
	\end{equation*}
\end{cor}

\begin{proof}
	If $f>\mathcal{D}\cdot \log$, then $\arctan \left(\frac{f}{\log}\right)\in \mathcal{H}_{>0}\setminus \mathcal{D}$, so $\nu_{\log}(f)\in \mathcal{B}\setminus \mathcal{D}$.
\end{proof}

For $k\in \mathbb{Z}$, we define
	\begin{align*}
		\mathcal{D}_k:= & \{ f\in \mathcal{D}: \space \level (f)=k  \},\\
		\mathcal{D}_{\geq k}:= & \{ f\in \mathcal{D}: \space \level (f)\geq k  \},\\
		\mathcal{J}:= & \mathcal{H}_{>0} \setminus \left(  \mathcal{D}_{\geq -1}  \cdot \log   \right).
	\end{align*}

\begin{exc} \label{nu_log_scale}
	Using Corollary \ref{cor:levelnulog}, prove the following observations:
	\begin{enumerate}
		\item $\mathcal{D}_{-1}\subseteq \mathcal{D}_{-1}\cdot \log $ and $\mathcal{D}_{ 0}\cap (\mathcal{D}_{-1}\cdot \log) = \emptyset$; in particular, the sets $\mathcal{J}$, $\mathcal{D}_{-1}\cdot \log$ and $\mathcal{D}_{\geq 0}$ form a partition of $\mathcal{H}_{>0}$.
		\item $\nu_{\log}(\mathcal{J}) \subseteq \mathcal{D}_{-1} \cdot \log$.
		\item $\nu_{\log}(\mathcal{D}_{-1}\cdot \log)= \mathcal{D}_0$.
		\item $\nu_{\log}(\mathcal{D}_{k})=\mathcal{D}_{k+1}$ for $k\in \mathbb{N}$.
	\end{enumerate}
\end{exc}

The previous exercise suggests the following definition for germs in $\H_{>0}$:

\begin{df} \label{al_def}
	The \emph{angular level}\index{angular level|textbf} $\,\text{al}:\mathcal{H}_{>0}\longrightarrow \{ -1, 0, 1, \ldots  \}$ is defined as
	\begin{equation*}
		\text{al}(f):= \max \{ -1, \level(\nu_{\log}(f))  \}.
	\end{equation*}
\end{df}

\begin{prop} \label{al_prop}
	The angular level\index{angular level} is decreasing and, for $f\in \mathcal{H}_{>0}$, we have
	\begin{enumerate}
		\item $\al(\nu_{p_r}(f))=\al(\nu_{m_r}(f))=\al(f), $ for $r>0$;
		\item $\al(\nu_{\log}(f))=\al (f)+1$;
		\item if $f\in \mathcal{H}_{\text{sr}}, $ then $\al(\nu_{\exp}(f))=\al(f)-1$.
	\end{enumerate}
\end{prop}

\begin{proof}
	Part 1 is left as an exercise; Parts 2 and 3 follow from Exercise \ref{nu_log_scale}.
\end{proof}

\begin{cor} \label{al_cor}
	Let $w \in E^\circ$, and let $f$ be in the domain of $\nu_w$. Then
	\begin{equation*}
		\al(\nu_w(f))= \al(f)- \level (w).
	\end{equation*}
\end{cor}

\begin{proof}
	By induction on the compositional length of $w$, using Proposition \ref{al_prop}.
\end{proof}

\begin{expl}
	\label{al_expls}
	\begin{enumerate}
		\item If $f \in \bo\setminus\D$, then $\level(f) = -\infty$ and $f \in \D_{\ge 1}\cdot\log$, so that $\text{al}(f) = 0$.  Thus, if $U=U_f \subseteq \LL$ is a standard power domain\index{standard power domain}, then $\lim_{x \to +\infty}f(x) = \frac\pi2$, so that $\text{al}\left(f\right) = 0$.
		\item If $f \in \I$, then $\text{al}(f) \in \{-1,0\}$; in particular, if $\log = o(f)$, then $\text{al}(f) = -1$.
		\item If $f \in \D$, then $\text{al}(f) \ge 0$; in particular, if $f = o\left(\frac1\log\right)$, then $\text{al}(f) = \level(f)+1$.  Thus, $\text{al}(1/\exp_{k-1}) = k$, for $k \in \NN$.
		\item For $S:= \set{z \in \CC:\ \text{Re}(z) > 0,\ |\text{Im}(z)| < \pi}$, the set $\pi_0^{-1}(S)$ is a strictly real domain\index{strictly real domain}\index{real domain} $U_f$ with $f \sim \arctan(\pi/x)$.  Since $\arctan(\pi/x) \sim \pi/x = o\left( 1/\log x\right)$ as $x \to +\infty$, it follows that $\level(f) = 0$ and, by the previous example, that $\text{al}(f) = 1$.
	\end{enumerate}
\end{expl}

In order to describe the continuation properties of general $f\in \mathcal{H}_{>0}$, we need to relax the notion of definable real domain\index{real domain}, while keeping in mind the scale\index{scale} provided by the angular level\index{angular level}.
\begin{df}
	Let $\lambda,k \in \mathbb{Z}$, $U,V\subseteq \mathbb{L}$ and $\phi:U\longrightarrow V$.
	\begin{enumerate}
		\item $U$ is a $k$\emph{-domain}\index{k-domain@\ensuremath{k}-domain|textbf} if there exist $f,g\in \mathcal{H}$ of angular level\index{angular level} $k$ such that $U_f\subseteq U \subseteq U_g$.
		\item $\phi$ has \emph{angular level}\index{angular level} $\lambda$ if $U$ is an $l$-domain for some $l\geq -1$ and, for $k \geq \max\{ \lambda-1, l  \}$ and every $k$ domain $U'\subseteq U$, the image $\phi(U')$ is a $(k-l)$-domain.
	\end{enumerate}
\end{df}

\begin{expl}
	\begin{enumerate}
		\item  $\mathfrak{m}_r$ and $\mathfrak{p}_r$ have angular level\index{angular level} 0, $\mathfrak{exp}$ has angular level\index{angular level} -1, and $\mathfrak{log}$ has angular level\index{angular level} 1.
		\item $\mathfrak{t}_a$ has angular level\index{angular level} 0.
		\item Let $w\in E^\circ$ be of level $\lambda=\eh(w)$, and set $\eta:= \max \{ \lambda,0 \}$. Then, by earlier observations, it follows that there exist an $(\eta-1)$-domain $U\subseteq \mathbb{L}$ and an injective holomorphic continuation $\mathfrak{w}: U \longrightarrow \mathbb{L}$ of $w$ such that $\mathfrak{w} $ has angular level\index{angular level} $\lambda$.
	\end{enumerate}
\end{expl}

The third example above serves as the prototype for all infinitely increasing germs in $\H$:

\begin{theorem}[Simplified Continuation Theorem 1.1 of \cite{MR3934482}]\label{thm:cont}
	Let $f\in \mathcal{I}$ and $\eta:= \max \{ \eh(f),0 \}$ and $\lambda:=\level(f)\geq \eta$. Then there exist an $(\eta -1)$-domain $U$, an $(\eta-\lambda-1)-$domain $V$ and a biholomorphic continuation $\mathfrak{f}:U\longrightarrow V$ of $f$ that has angular level\index{angular level} $\lambda$.
\end{theorem}

The proof of this theorem is quite involved.  The main step is to prove it for $f \in \E$, by induction on $\eh(f)$; the case for general $f$ then follows easily from Theorem \ref{Hanexp-construction}.  For $f \in \E$, we proceed by induction on $\eh(f)$; however, the statement of Theorem \ref{thm:cont} is not precise enough for the inductive argument to go through (whence the label ``Simplified'').  The full Continuation Theorem 7.3 of \cite{MR3934482} involves quite a bit more terminology needed to keep track of in order for the induction to go through.

Combining the Uniqueness Principle and the Continuation Theorem 7.3 of \cite{MR3934482}, we obtain a converse of the latter; we again defer to \cite{MR3934482} for the proof.

\begin{prop}[Proposition 8.3 of \cite{MR3934482}] \label{cont_converse}
	Let $f\in \mathcal{I}$ and $\eta\in \mathbb{N}$, and assume that $f$ has a holomorphic continuation $\mathfrak{f}:U\longrightarrow H_\mathbb{L}(a)$, where $U$ is a $(\eta-1)-$domain and $a>0$. Then $\,\eh(f)\leq \eta$.
\end{prop}

This proposition provides bounds for the exponential height of the compositional inverse of an $f \in \I$ in terms of the exponential height and the level of $f$:

\begin{cor}[Corollary 8.5 of \cite{MR3934482}] \label{comp_inverse_eh}
	Let $f\in \mathcal{I}$, $\eta:= \max \{ \eh(f),0 \}$ and $\lambda:=\level(f)$. Then we have
	$$ -\lambda \leq \eh\left(f^{-1}\right) \leq \eta-\lambda  .$$
\end{cor}

\begin{proof}
	Let $\mathfrak{f}:U\longrightarrow V$ be a biholomorphic continuation of $f$ of angular level\index{angular level} $\lambda$ obtained from the Continuation Theorem \ref{thm:cont}. Then $\mathfrak{f}^{-1}$ is a continuation of $f^{-1}$, and since $U\subseteq H_\mathbb{L}(a)$ for some $a>0$ and $U$ is an $(\eta-\lambda-1)-$domain, the corollary follows from Proposition \ref{cont_converse} and the fact that $-\lambda = \level\left(f^{-1}\right) \le \eh\left(f^{-1}\right)$ by Proposition \ref{prop:levelproperties} and Exercise \ref{compare_level_and_eh}.
\end{proof}

\section{Construction of \texorpdfstring{$(\K,\la,T)$}{(K,la,T)}} \label{K-construction}

For our intended construction of the qaa field $(\K,\la,T)$ extending both $(\F,L,T)$ and $(\H,\la,\Phi)$ we need, for certain $f,g \in \I$, bounds on $\eh\left(f\circ g^{-1}\right)$ similar to those in Corollary \ref{comp_inverse_eh}.

\begin{df}
	$f\in \mathcal{H}_{>0}$ is \emph{simple} if\index{simple germ|textbf} $\eh(f)=\level(f)$.
\end{df}

\begin{expl}
	By Exercise \ref{compare_level_and_eh}, convergent transmonomials are simple.  More generally, a transseries is \emph{purely infinite}\index{purely infinite} if its support consists of large transmonomials all of which have the same exponential height; we let $\U$ be the set of all germs $f \in \H$ such that $\Phi(f)$ is purely infinite\index{purely infinite}.  Then every germ in $\U$ is simple.
\end{expl}

\begin{prop}[Corollary 8.11 of \cite{MR3934482}] \label{simple_comp_eh}
	Let $f,g\in \mathcal{I}$ be simple. Then we have
	\begin{equation*}
		\level(f)-\level(g) \leq \eh \left(f\circ g^{-1}\right) \leq \max \{ \level(f)-\level(g), 0  \}.
	\end{equation*}
\end{prop}

The proof of this proposition is similar to the proof of Corollary \ref{comp_inverse_eh}, but slightly more involved; we defer to \cite{MR3934482} for the details.  It has two interesting consequences:\medskip

\noindent\textbf{Consequence 1.} The set $\S_0$ of simple germs of level 0 is a group under composition.\medskip

\noindent\textbf{Consequence 2.}
If $f,g\in \I$ are simple and $f<g$, then $\level(f)\leq \level(g)$, so by Proposition \ref{simple_comp_eh} we have $\eh\left(f\circ g^{-1}\right)\leq 0$. By Theorem \ref{thm:cont}, it follows that $f\circ g^{-1}$ has a holomorphic continuation $\h$ on some $(-1)-$domain that maps $k-$domains to $(k-(\level(f)-\level(g))$-domains. In particular, if $\,\level(f)= \level(g)$, then $\h$ maps every 0-domain to a 0-domain.\medskip

Indeed, a more careful argument shows that germs of the form $e^x \circ \left(f\circ g^{-1}\right)$, where $f$ and $g$ are simple germs in $\I$, can serve as monomials in place of the monomials $\log_k$ used to construct $(\F,L,T)$ in Section \ref{first_Ilyashenko_algebra}:

\begin{theorem}[Admissibility Theorem 2.6 of \cite{MR4078486}] \label{adm_thm}
	Let $f_0 > \ldots > f_k$ be simple germs in $\mathcal{I}$ such that $f_j = o(f_i)$ whenever $i < j$. Then for each $0\leq i<j\leq k$, the following hold:
	\begin{enumerate}
		\item for every standard power domain\index{standard power domain} $V$, there exists a standard power domain\index{standard power domain} $U$ and a holomorphic continuation $\mathfrak{f}_{ij}$ of $f_j\circ f_i^{-1}$ on $U$ such that $\f_{ij}(U)\subseteq V$; 
		\item the tuple $e^x \circ \left(f_{i+1}\circ f_i^{-1}, \ldots , f_{k}\circ f_i^{-1}\right)$ of germs generates a scale\index{scale} on every standard power domain\index{standard power domain}.
	\end{enumerate}
\end{theorem}

For tuples as in the previous theorem, we can mimic the construction of $(\F_k,L,T_k)$ of Section \ref{first_Ilyashenko_algebra}:

\begin{prop}[Corollary 7.10 and Proposition 7.12 of \cite{MR4078486}] \label{admissible_Ilyashenko}
	Let $f_0 > \ldots > f_k$ be simple germs in $\mathcal{I}$ such that $f_j = o(f_i)$ when $i < j$, and set $f:=(f_0, \ldots , f_k) $ and $N_f:= \langle e^x \circ f\rangle \subseteq \H$.
	\begin{enumerate}
		\item There is a qaa field $(K_f,N_f, T_f)$ extending $(\S(N_f),N_f,T_{N_f})$.
		\item if $g_0 > \ldots > g_l$ in $\mathcal{I}$ are simple such that $g_j = o(g_i)$ when $i < j$, and if $\{ f_0, \ldots, f_k   \}\subseteq  \{ g_0, \ldots , g_l   \}$, then $(K_g,N_g, T_g)$ extends $(K_f,N_f, T_f)$.
		\item If $\,f_i = \log_i\,$ for each $i$, then $(\K_f,N_f, T_f) = (\F_k,L,T_k)$.
	\end{enumerate} 
\end{prop}

\begin{proof}[Sketch]
	Due to the Admissibility Theorem \ref{adm_thm}, the construction depicted in the graphic in Step $k+1$ of Section \ref{first_Ilyashenko_algebra} goes through as indicated in the graphic below:
	\begin{equation*}
	\scalebox{.9}{$
		\begin{matrix}
		\RR & \xrightarrow{\text{(UP)}} & \begin{bmatrix} \K_0 = \F_0 \\ e^{x} \circ (x) \end{bmatrix} \bigskip\\
		& \swarrow \circ \left(f_k \circ f_{k-1}^{-1}\right) \swarrow &  \bigskip\\
		\begin{bmatrix} \K_1' \\ e^{x} \circ \left(f_k \circ f_{k-1}^{-1}\right) \end{bmatrix} & \xrightarrow{\text{(UP)}} & \begin{bmatrix} \K_1 \\ e^{x} \circ \left(x,f_k \circ f_{k-1}^{-1}\right) \end{bmatrix} \bigskip\\
		& \swarrow \circ\left(f_{k-1} \circ f_{k-2}^{-1}\right) \swarrow &  \bigskip\\
		& \vdots & \bigskip\\
		& \xrightarrow{\text{(UP)}} & \begin{bmatrix} \K_{k-1} \\ e^{x} \circ \left(x,f_2 \circ f_{1}^{-1}, \dots, f_k \circ f_{1}^{-1}\right) \end{bmatrix} \bigskip\\
		& \swarrow \circ \left(f_1 \circ f_{0}^{-1} \right) \swarrow &  \bigskip\\
		\begin{bmatrix} \K_k' \bigskip\\ e^{x} \circ \left(f_1 \circ f_{0}^{-1}, \dots, f_k \circ f_{0}^{-1}\right) \end{bmatrix} & \xrightarrow{\text{(UP)}} & \begin{bmatrix} \K_k \\ e^{x} \circ \left(x,f_1 \circ f_{0}^{-1}, \dots, f_k \circ f_{0}^{-1}\right) \end{bmatrix} \bigskip\\
		& \swarrow \circ f_0 \swarrow &  \bigskip\\
		\begin{bmatrix} \K_f \\ e^{x} \circ f \end{bmatrix}. &
		\end{matrix}$
	}
	\end{equation*}
	This adjusted construction leads to the qaa field $(\K_k,N_k,T_k)$, where $$N_k:= \left\langle e^x \circ \left(x, f_1 \circ f_0^{-1}, \dots, f_k \circ f_0^{-1}\right)\right\rangle;$$ we then carry out one final right shift by composition with $f_0$ on the right to obtain the claimed qaa field $(\K_f, N_f, T_f)$ of Part 1.  We refer to the proof of Proposition 7.12 of \cite{MR4078486} for the proof of Part 2, while Part 3 follows from the way we defined $(K_f, N_f, T_f)$.
\end{proof}

Finally, we let $\X$ be the set of all finite subsets $F$ of $\U$ satisfying 
$$f(t) = o(g(t)) \quad\text{or}\quad g(t) = o(f(t)) \text{ as } t \to +\infty,$$
whenever $f,g \in F$ are distinct,
and we partially order $\X$ by set inclusion.  Then, by Proposition \ref{admissible_Ilyashenko}(2), there is a qaa field $(K,\mathcal{L}, T)$ that is obtained as the direct limit over $\X$ of all corresponding qaa fields $(K_f,N_f, T_f)$ obtained by Proposition \ref{admissible_Ilyashenko}(1). 

\begin{theorem}[Theorem 1.13 of \cite{MR4078486}]\label{Closure_thm}
	\begin{enumerate}
		\item $(\K,\la, T)$ is a qaa field extending each $\left(\K_f, N_f, T_f\right)$ with $f \in \X$.
		\item $(\K,\la,T)$ extends the qaa field $(\F,L,T)$ constructed in Section \ref{first_Ilyashenko_algebra}.
		\item $(\K,\la,T)$ extends the qaa field $(\H,\la,\Phi)$.
		\item $\K$ is closed under differentiation; in particular, $\K$ is a Hardy field.
	\end{enumerate}
\end{theorem}

The proof of this theorem, especially of Part 4, is rather involved; we refer the reader to \cite{MR4078486}.
As pointed out in the Concluding Remarks of \cite{MR4078486}, $\K$ is not closed under composition, not even under left composition with $\exp$.


\end{document}